\documentclass[11pt,a4paper]{article}
\usepackage[T1]{fontenc}
\usepackage{lmodern}
\usepackage{amsmath,amssymb,amsthm}
\usepackage[a4paper,margin=27mm,top=23mm,bottom=23mm]{geometry}
\usepackage{microtype,graphicx,booktabs,xcolor,placeins}
\usepackage[colorlinks=true,linkcolor=black,citecolor=black,urlcolor=teal!55!black]{hyperref}
\usepackage{enumitem,float}
\usepackage{ponsbatle-tikz}
\setlist{itemsep=2pt,topsep=5pt,parsep=0pt}
\newtheorem{theorem}{Theorem}[section]
\newtheorem{proposition}[theorem]{Proposition}
\newtheorem{lemma}[theorem]{Lemma}
\newtheorem{corollary}[theorem]{Corollary}
\theoremstyle{remark}
\newtheorem{remark}[theorem]{Remark}
\DeclareMathOperator{\Inj}{Inj}
\newcommand{\paperauthor}{Miquel Pons Viver}
\title{A bijection between tree-child networks\\ and the Pons--Batle words}
\author{\paperauthor}
\date{}
\hypersetup{pdftitle={A bijection between tree-child networks and the Pons-Batle words},pdfsubject={Combinatorics of labelled phylogenetic networks}}
\begin{document}
\begin{center}
  {\LARGE\bfseries A bijection between tree-child networks\\[3pt]
   and the Pons--Batle words\par}
  \ifx\paperauthor\empty\else\smallskip{\large\paperauthor\par}\fi
\end{center}
\vspace{2pt}
\begin{abstract}
We give a bijective proof of the Pons--Batle identity. A binary tree-child
network with $n$ labelled leaves and $r$ reticulations is encoded by a word
on $n-1$ letters and an ordered tuple of $r$ distinct leaf labels. To encode
or decode, we match the two pieces of a flagged root split with the two
pieces cut from an auxiliary multigraph. Both cuts record the same attachment
data. Reversing at most one crossing bit per cut makes the maps inverse after
the root flag is forgotten. The construction recovers the Pons--Batle tree
encoding and the Fuchs--Yu--Zhang word at maximal reticulation.
\end{abstract}

\section{Introduction}

A phylogenetic tree represents the successive splitting of ancestral lineages.
A rooted phylogenetic network can also represent events in which lineages
meet, such as hybridization or recombination. In a binary network a split
has one incoming arc and two outgoing arcs, and a \emph{reticulation} has
two incoming arcs and one outgoing arc. We orient the arcs from ancestors
to descendants and label the leaves by the taxa. The network is
\emph{tree-child} if each nonleaf has at least one child of indegree one,
either a bifurcation or a leaf. Figure~\ref{fig:definition} shows how
changing two arcs can destroy this property.

\ifdefined\TCFigure\else
  \documentclass[border=2pt]{standalone}
  \usepackage{ponsbatle-tikz}
  \TCStandalonetrue
  \begin{document}
\fi

\TCFigure{H}{.90}{%
\begin{tikzpicture}[tc diagram,x=1in,y=1in,
    retic input/.style={tc crossing,draw=tcMuted},
    tested input/.style={tc crossing,draw=tcOrange,line width=1.9pt}]
  \path[use as bounding box] (0,-.12) rectangle (6.32,3.63);

  \foreach \shiftX/\fails/\heading/\accent/\tint in {
    .13/0/Tree-child/tcTeal/tcPaleGreen,
    3.22/1/Non-tree-child/tcOrange/tcWarm}{
    \begin{scope}[xshift=\shiftX in]
      \node[tc title,anchor=center] at (1.43,3.43) {\heading};
      \coordinate (plant) at (1.43,3.11);
      \coordinate (root)  at (1.43,2.83);
      \coordinate (p)     at (.34,2.39);
      \coordinate (q)     at (.62,1.88);
      \coordinate (a)     at (2.43,2.39);
      \coordinate (b)     at (2.48,1.44);
      \coordinate (h1)    at (1.44,1.62);
      \coordinate (h2)    at (1.56,.76);
      \coordinate (l1)    at (.21,.53);
      \coordinate (l2)    at (1.63,1.22);
      \coordinate (l3)    at (1.56,.45);
      \coordinate (l4)    at (2.63,.53);

      \foreach \from/\to in {plant/root,root/p,root/a,p/q,a/b,b/l4,h1/l2,h2/l3}
        \draw[tc edge] (\from) -- (\to);
      \foreach \from/\to in {a/h1,b/h2}
        \draw[retic input] (\from) -- (\to);
      \draw[tested input] (q) -- (h2);
      \ifnum\fails=0\relax
        \draw[retic input] (p) -- (h1);
        \draw[tc edge,draw=tcTeal,line width=1.9pt] (q) -- (l1);
      \else
        \draw[tested input] (q) -- (h1);
        \draw[tc edge] (p) -- (l1);
      \fi

      \node[tc plant] at (plant) {};
      \foreach \v in {root,p,a,b}
        \node[tc fork] at (\v) {};
      \foreach \v in {h1,h2}
        \node[tc retic,draw=tcInk,fill=white] at (\v) {};
      \node[tc ring,draw=\accent,fill=\tint,line width=1.4pt,
        minimum size=9pt] at (q) {};
      \node[tc fork,draw=\accent,fill=\accent,minimum size=2.3pt] at (q) {};
      \node[tc text,anchor=east,xshift=-7pt] at (p) {$p$};
      \node[tc text,text=\accent,anchor=east,xshift=-9pt] at (q) {$q$};
      \node[tc text,anchor=east,xshift=-3pt,yshift=-9pt] at (h1) {$h_1$};
      \node[tc text,anchor=west,xshift=7pt,yshift=-3pt] at (h2) {$h_2$};
      \foreach \taxon in {1,2,3,4}{
        \node[tc leaf] at (l\taxon) {};
        \node[tc hanging taxon] at (l\taxon) {\taxon};
      }
    \end{scope}
  }
  \draw[tc edge,draw=tcMuted] (.57,.065) -- (.94,.065);
  \node[tc note,anchor=west] at (1.02,.065) {Child of indegree 1};
  \draw[retic input] (3.48,.065) -- (3.85,.065);
  \node[tc note,anchor=west] at (3.93,.065) {Child of indegree 2};
\end{tikzpicture}%
}{%
\caption{Testing the tree-child condition. Both networks have four labelled leaves and two reticulations (diamonds). Arcs point downwards; a dashed arc enters a reticulation. On the left every internal vertex has a child of indegree one. At $q$ this child is leaf~1. The right panel replaces $p\to h_1$ and $q\to 1$ by $p\to 1$ and $q\to h_1$. Both children of $q$ are now reticulations, $h_1$ and $h_2$, thus violating the tree-child condition.}
\label{fig:definition}
}
\TCFinishFigure

Write $\mathcal{TC}(X,r)$ for the isomorphism classes of finite simple
acyclic directed graphs of this kind with $r$ reticulations and leaves
bijectively labelled by a totally ordered $n$-element set $X$. A unique
\emph{plant}, of degrees $(0,1)$, reaches every vertex. Leaves have degrees
$(1,0)$, and each remaining vertex is a bifurcation or a reticulation.
Isomorphisms preserve the leaf labels.

Cardona, Rossell\'o and Valiente introduced the class and showed that the multiset of leaf-indexed path-count vectors of its vertices determines the network up to isomorphism~\cite{CRV}. For a binary tree-child network one can also decide in linear time whether it displays a given binary tree on the same taxa, that is, whether it contains a subdivision of the tree~\cite{JM}.

The tree-child condition gives
each vertex a path to a leaf along which every vertex after the first has
indegree one. Every path from the plant to this leaf passes through the
starting vertex. Deleting the two incoming arcs at each reticulation therefore
leaves $r+1$ rooted trees, each with a leaf of the original network.
In particular $r\le n-1$. At equality every component has a single leaf
and is a path. Fuchs, Yu and Zhang encoded these maximally reticulated
networks, with leaf labels removed, by words in which each of $n-1$ letters
occurs three times~\cite[Proposition~2]{FYZ}.

Pons and Batle extended that word class to $\mathcal C_{n-1,r}$, where
letters $1,\ldots,r$ occur three times and the other letters occur twice.
Second occurrences appear in increasing order, as do third occurrences.
For instance $21121$ belongs to $\mathcal C_{2,1}$.
In 2021 they conjectured that the number of labelled networks is
$n!/(n-r)!$ times the number of these words. Their formula agreed
with the counts of Cardona and Zhang through eight leaves, and they asked
for a map with equally large fibres~\cite{CZ,PonsBatle2021}.

In the following theorem the elements of each fibre are indexed by ordered
$r$-tuples of distinct taxa. We write $[r]=\{1,\ldots,r\}$ and take $[0]=\varnothing$.

\begin{theorem}\label{thm:main}
For every $n=|X|\ge1$ and $0\le r\le n-1$ there is an explicit recursive
bijection
\[
 E_{X,r}:\quad \mathcal{TC}(X,r)\longrightarrow
           \mathcal C_{n-1,r}\times\Inj([r],X).
\]
It restricts at $r=0$ to the Pons--Batle tree encoding. At $r=n-1$ its word
is the Fuchs--Yu--Zhang word, with the terminal labels of the nonroot path
components as its augmentation.
\end{theorem}

Taking cardinalities in Theorem~\ref{thm:main} proves the identity
\[
    |\mathcal{TC}(X,r)|=\frac{n!}{(n-r)!}\,|\mathcal C_{n-1,r}|
\]
of Pons and Batle~\cite[Conjecture~1]{PonsBatle2021}.
Fuchs, Liu and Yu had already encoded the one-component networks, in which
every reticulation has a leaf child. In their words each third occurrence
immediately follows a second occurrence~\cite[Theorem~1]{FLY}. In 2024, Chang, Fuchs, Liu,
Wallner and Yu connected arbitrary tree-child networks to a different
word class~\cite[Theorem~3.4]{Chang}. In January 2026 Lin, Liu, Liu,
Liu and Xin proved the identity relating the two counts, completing the
enumerative proof~\cite{Lin}. Liu, Wallner and Yu developed a tableau and
lattice-path interpretation and verified the identity for all $n$ and
$r\le250$~\cite{LWY}. Two subsequent preprints give further proofs.
Hao Yu and Louxin Zhang derived the counting recurrence by splitting a
network at its root~\cite[Theorem~6.4]{YuZhang}. Lin, Liu and Liu gave a
bijective proof of a tableau symmetry that implies the identity, using
an involution on decorated networks~\cite[Theorems~1.2 and~3.3]{LLL}.

Our construction starts from the root split of Hao Yu and Louxin Zhang.
At an ordinary root we mark one of two branches. When a top branch enters
a reticulation, the split instead stores a binary flag. On the word side,
a multigraph with ordered reticulation inputs
admits a matching cut. The remaining difficulty is to forget the root mark
consistently on both sides. Figure~\ref{fig:turn} shows the single crossing
whose two choices can be interchanged to achieve this.
Section~\ref{sec:bridge} proves that this correction gives inverse maps.

\section{Cutting and grafting a tree-child network}\label{sec:physical-cut}

The underlying root split is that of Hao Yu and Louxin Zhang~\cite[Definition~3.1, Lemmas~3.2 and~3.4, and Proposition~3.5]{YuZhang}. We specify the intrinsic orders, the flag at a reticulate top child and the data that recover every attachment.

Let $N$ be a planted binary tree-child network on the totally ordered leaf set
$X$, with $n=|X|\geq 2$ and $r$ reticulations. Write $\rho$ for its planted
root and $w$ for the child of $\rho$. Then $w$ is a bifurcation. A
\emph{tree arc} is an arc whose head has indegree one, including the stem
out of the planted root. A \emph{free site} is the planted root or a
bifurcation with two tree arcs out of it.

\paragraph{Intrinsic orders.}
For any such network, delete all arcs entering reticulations. The resulting
rooted trees have roots at the plant and at the reticulations. Every vertex
reaches a labelled leaf along tree arcs, by the tree-child condition. Write
$D(v)$ for the nonempty set of leaves so reached from $v$. Distinct components
have disjoint leaf sets, as do the tree children of a single vertex. In each
component order the tree children by increasing $\min D(v)$, numbering them
from zero. Name a vertex by the pair consisting of its component's increasing
list of leaf labels and its address from the component root in this child
order. Use the empty list as the name of the plant component. Order these pairs
lexicographically, with a proper prefix preceding its extensions. This orders
vertices and hence orders tree arcs by the pair of endpoint names, tail first.
Number the free sites from zero, with the plant first and the other sites in
vertex order. In a network with $m$ leaves and $i$ reticulations there are
$2m+i-1$ tree arcs and $m-i$ free sites. Indeed, balancing degrees gives
$m+i-1$ bifurcations. Exactly $2i$ of them are parents of reticulations, since
the two parents of each reticulation are distinct and no bifurcation can be a
parent of two reticulations. Each leaf and each bifurcation has one incoming
tree arc.

\paragraph{The cut.}
Give $N$ a flag $b\in\{0,1\}$. If both children of $w$ have indegree one,
let $x$ be child $b$ in increasing order of the minima of their tree-descendant
leaf sets. Call this an \emph{ordinary} flag. If one child is a reticulation,
let $x$ be that child for both values of $b$. Call this an \emph{exceptional}
flag. In either case let $y$ be the other child. The target consists of $x$
and all its descendants. The source consists of all vertices strictly below
$w$ outside the target. An arc from the source to the target is a
\emph{crossing}. Delete the crossings, add a new plant over $y$ in the
source and one over $x$ in the target, and suppress all crossing tails in
the source and all crossing heads in the target. Suppression replaces a
vertex of indegree and outdegree one and its two arcs by a single arc.
Denote the resulting networks by $F$ and $T$, respectively.
Figure~\ref{fig:cut} illustrates the cut.

\ifdefined\TCFigure\else
  \documentclass[border=2pt]{standalone}
  \usepackage{ponsbatle-tikz}
  \TCStandalonetrue
  \begin{document}
\fi
\TCFigure{!htbp}{.96}{%
\begin{tikzpicture}[tc diagram,x=1pt,y=.96pt,
    source arc/.style={tc edge,draw=tcBlue},
    target arc/.style={tc edge,draw=tcTeal},
    source fork/.style={tc fork,draw=tcBlue,fill=tcBlue},
    target fork/.style={tc fork,draw=tcTeal,fill=tcTeal},
    source leaf/.style={tc leaf,draw=tcBlue,fill=tcBlue},
    target leaf/.style={tc leaf,draw=tcTeal,fill=tcTeal},
    source label/.style={text=tcBlue},
    target label/.style={text=tcTeal}]
  \path[use as bounding box] (0,-23) rectangle (456,204);
  \node[tc title] at (152,198) {Ordinary root};
  \node[tc title] at (383,198) {Exceptional root};
  \draw[draw=tcRule] (6,188) -- (298,188) (313,188) -- (450,188);
  \draw[draw=tcRule] (305,-9) -- (305,203);
  \foreach \flag/\offset/\leftrole/\rightrole/\sourceTaxon/\targetTaxon
      in {0/76/x/y/2/1,1/228/y/x/1/2}{%
    \begin{scope}[shift={(\offset,0)}]
      \ifnum\flag=0
        \tikzset{left arc/.style={target arc},right arc/.style={source arc},
          left fork/.style={target fork},right fork/.style={source fork},
          left leaf/.style={target leaf},right leaf/.style={source leaf},
          left label/.style={target label},right label/.style={source label}}
      \else
        \tikzset{left arc/.style={source arc},right arc/.style={target arc},
          left fork/.style={source fork},right fork/.style={target fork},
          left leaf/.style={source leaf},right leaf/.style={target leaf},
          left label/.style={source label},right label/.style={target label}}
      \fi
      \node[tc text] at (0,178) {Flag $b=\flag$};
      \coordinate (top) at (0,147);
      \coordinate (p) at (-27,127);
      \coordinate (q) at (27,127);
      \coordinate (h) at (0,104);
      \draw[tc edge] (0,163) -- (top);
      \draw[left arc] (top) -- (p) -- (-36,85);
      \draw[right arc] (top) -- (q) -- (36,85);
      \ifnum\flag=0
        \draw[target arc] (p) -- (h);
        \draw[tc crossing,tc mark] (q) -- (h);
      \else
        \draw[target arc] (q) -- (h);
        \draw[tc crossing,tc mark] (p) -- (h);
      \fi
      \draw[target arc] (h) -- (0,85);
      \node[tc plant] at (0,163) {};
      \node[tc fork] at (top) {};
      \node[tc text,right=5pt] at (top) {$w$};
      \node[left fork] at (p) {};
      \node[right fork] at (q) {};
      \node[tc text,left label,left=5pt] at (p) {$p=\leftrole$};
      \node[tc text,right label,right=5pt] at (q) {$q=\rightrole$};
      \node[tc retic] at (h) {};
      \node[tc text,right=7pt] at (h) {$h$};
      \node[left leaf] at (-36,85) {};
      \node[target leaf] at (0,85) {};
      \node[right leaf] at (36,85) {};
      \node[tc hanging taxon,left label] at (-36,85) {1};
      \node[tc hanging taxon,text=tcTeal] at (0,85) {3};
      \node[tc hanging taxon,right label] at (36,85) {2};
      \draw[draw=tcRule] (-64,62) -- (64,62);
      \node[tc text,source label] at (-38,53) {Source $F$};
      \node[tc text,target label] at (31,53) {Target $T$};
      \draw[source arc] (-38,40) -- (-38,0);
      \node[tc plant] at (-38,40) {};
      \node[tc ring,draw=tcOrange,minimum size=5.5pt] at (-38,20) {};
      \node[source leaf] at (-38,0) {};
      \node[tc hanging taxon,text=tcBlue] at (-38,0) {\sourceTaxon};
      \draw[target arc] (31,40) -- (31,25) -- (13,0) (31,25) -- (49,0);
      \node[tc plant] at (31,40) {};
      \node[target fork] at (31,25) {};
      \node[tc note,text=tcTeal,anchor=west] at (41,22) {$\beta_1=1$};
      \node[target leaf] at (13,0) {};
      \node[target leaf] at (49,0) {};
      \node[tc hanging taxon,text=tcTeal] at (13,0) {\targetTaxon};
      \node[tc hanging taxon,text=tcTeal] at (49,0) {3};
    \end{scope}
  }
  \begin{scope}[shift={(382,0)}]
    \node[tc text] at (0,178) {Both flags $b=0,1$};
    \coordinate (w) at (-2,147);
    \coordinate (ep) at (-23,129);
    \coordinate (eq) at (-12,109);
    \coordinate (eh) at (26,107);
    \draw[tc edge] (-2,163) -- (w);
    \draw[source arc] (w) -- (ep) -- (-42,85) (ep) -- (eq) -- (-9,85);
    \draw[target arc] (w) -- (eh) -- (32,85);
    \draw[tc crossing,tc mark] (eq) -- (eh);
    \node[tc plant] at (-2,163) {};
    \node[tc fork] at (w) {};
    \node[tc text,right=5pt] at (w) {$w$};
    \node[source fork] at (ep) {};
    \node[tc text,source label,left=5pt] at (ep) {$p=y$};
    \node[source fork] at (eq) {};
    \node[tc text,left=6pt] at (eq) {$q$};
    \node[tc retic] at (eh) {};
    \node[tc text,target label,right=7pt] at (eh) {$h=x$};
    \foreach \xx/\num in {-42/1,-9/2}{
      \node[source leaf] at (\xx,85) {};
      \node[tc hanging taxon,text=tcBlue] at (\xx,85) {\num};
    }
    \node[target leaf] at (32,85) {};
    \node[tc hanging taxon,text=tcTeal] at (32,85) {3};
    \draw[draw=tcRule] (-64,62) -- (64,62);
    \node[tc text,source label] at (-30,53) {Source $F$};
    \node[tc text,target label] at (40,53) {Target $T$};
    \draw[source arc] (-30,40) -- (-30,25) -- (-48,0) (-30,25) -- (-12,0);
    \node[tc plant] at (-30,40) {};
    \node[source fork] at (-30,25) {};
    \node[tc ring,draw=tcOrange,minimum size=5.5pt] at (-21,12.5) {};
    \foreach \xx/\num in {-48/1,-12/2}{
      \node[source leaf] at (\xx,0) {};
      \node[tc hanging taxon,text=tcBlue] at (\xx,0) {\num};
    }
    \draw[target arc] (40,40) -- (40,0);
    \node[tc plant] at (40,40) {};
    \node[tc note,text=tcTeal,anchor=east] at (34,23) {$\beta_1=b$};
    \node[target leaf] at (40,0) {};
    \node[tc hanging taxon,text=tcTeal] at (40,0) {3};
  \end{scope}
\end{tikzpicture}%
}{%
\caption{The root cut. In the ordinary example, $\min D(p)=1$ and $\min D(q)=2$. Changing $b$ exchanges $x$ and $y$, but leaf~3 belongs to $T$ in both cuts. In the exceptional example both flags select $x=h$. Below each network are the pieces after deleting the dashed crossing and suppressing its endpoints. The ring marks the source attachment. In $T$, site~1 selects child~3 in the ordinary cuts, and site~0 stores $b$ in the exceptional cut.}
\label{fig:cut}
}
\TCFinishFigure

The target is closed under descendants. The vertex $y$ has the unique parent
$w$, so it lies in the source. Each crossing head $h\ne x$ has an incoming
arc on a path from $x$, besides its crossing arc. If $h=x$, its other incoming
arc was $w\to x$ and is now the target stem. Thus $h$ is a reticulation with
exactly one crossing parent. Conversely, when $x$ is reticulate, its second
parent must lie in the source by acyclicity. A crossing tail $p$ is a
bifurcation whose other child has indegree one and remains in the source.
Indeed, a path from $x$ to this child would have to pass through $p$.
In particular all crossing tails are distinct. In the target, the surviving
parent of $h$ is the new plant or a bifurcation whose other child has
indegree one. No two heads use the same surviving parent, since a
bifurcation has at most one reticulation child. Each $h$ also has a child of
indegree one. Suppressing $h$ therefore makes its surviving parent a free
site and singles out one outgoing arc of that site. In the source the
suppressed tails may be consecutive. Each maximal chain of them ends at a
child of indegree one, so it leaves one tree arc of $F$, possibly the stem.
These suppressions preserve the binary degrees and the tree-child condition.
They preserve simplicity because each shortcut ends at a vertex whose sole
incoming arc it replaces. The two pieces are acyclic as subdivisions of their
shortcuts give subgraphs of the original network with new stems.

Both pieces have leaves. A tree path from $y$ to a leaf stays in the source,
since none of its indegree-one vertices can be entered from the target. A
tree path starting at $x$ stays in the target. Deletion and suppression produce
no new leaves. Hence the leaf sets $X_F,X_T$ form an ordered partition of $X$
into two nonempty parts. If $i,j$ are the respective numbers of reticulations
and $c$ is the number of crossings, then $r=i+j+c$.
At an ordinary root a crossing exists precisely when the two descendant
sets of the children of $w$ intersect. Any crossing head lies in their
intersection. Conversely, a path from $y$ to a common descendant has a
first arc into the target. Thus interchanging the two ordinary arms
preserves the distinction between empty and nonempty crossing sets.

\begin{proposition}[Physical cut and graft]\label{prop:physical-cut}
Flagged networks $(N,b)$ are in bijection with the following data:
\begin{enumerate}
\item An ordered pair $(F,T)$ of planted binary tree-child networks on disjoint
nonempty leaf sets whose union is $X$, with $i$ and $j$ reticulations,
respectively.
\item A selection of $c=r-i-j\geq 0$ distinct free sites of $T$, written
$s_1<\cdots<s_c$ in free-site order, and a bit $\beta_k$ for each $s_k$.
\item For every tree arc $e$ of $F$ in tree-arc order, a possibly empty
list $L_e$. Together the lists contain each $k\in\{1,\ldots,c\}$ exactly
once.
\end{enumerate}
The exceptional flags correspond exactly to data in which site zero is selected.
\end{proposition}

\begin{proof}
In the cut, index the crossing heads by their free sites in $T$. At a
bifurcation $s_k$, let $\beta_k$ be the index of the child on the arc left by
suppressing head $k$, using the child order in $T$. At site zero the arc is
forced, and we put $\beta_k=b$. Each list $L_e$ records, from tail to head of
$e$, the indices of the crossing tails suppressed on $e$. Site zero is used
precisely when $x$ was a crossing head, equivalently when $x$ was reticulate.

Conversely, start with any of the stated data. For each $s_k$, subdivide the
arc to child $\beta_k$ of $s_k$ by a new vertex $h_k$, taking the unique
stem arc when $s_k=0$. All choices of children refer to the original $T$.
Subdivide each $e$ of $F$ by new vertices $p_k$ in the order $L_e$, starting
at its tail. Insert the arcs $p_k\to h_k$. Delete both temporary plants,
attach their former children to a new bifurcation $w$, and put a new plant
above $w$. Here ``former children'' refers to the children after subdivision,
so a new vertex on either stem is retained.

Every new $p_k$ retains an indegree-one child on its source arc, and every
new $h_k$ has an indegree-one target child. Replacing a source tree arc by a
chain of tree vertices leaves its original tail with a tree child. A selected
target bifurcation keeps its other tree child, since each site was selected
at most once. The new $w$ always has a tree child on the source side. The
specified degrees and tree-child condition follow also when a stem carries a
subdivision. The new graph is simple, since the crossings have distinct new
endpoints on disjoint sides. A directed cycle contained on one side would
project to a cycle in $F$ or $T$. A directed cycle using a crossing would
need an arc from target to source. There is no such arc, and the new top
vertices cannot be reached from either side. Hence arbitrary list lengths,
orders and choices of target bits give valid networks.

The child of $w$ leading into the target reaches exactly the target side.
Every target vertex is reached within that side, and no arc leads back into
the source. If site zero was selected, this child is $h_k$ on the subdivided
target stem, and its stored bit $\beta_k$ supplies the exceptional flag. If
site zero was not selected, both children of $w$ have indegree one. Set $b$
to the rank of the target child among the two children of $w$, using their
tree-descendant minima in the \emph{newly grafted network}. The cut then
deletes exactly the arcs $p_k\to h_k$ and reverses the subdivisions in their
recorded order. Conversely, grafting the data of any cut restores all its
vertices, incidences and its flag, up to label-preserving isomorphism. The
two smaller leaf sets guarantee strict descent whenever the correspondence
is applied recursively.
\end{proof}

At an exceptional root, both values of the flag $b$ yield the same pieces $F$
and $T$. Figure~\ref{fig:exception} shows how the bit stored at site~0 of $T$
recovers the original flag.
\ifdefined\TCFigure\else
  \documentclass[border=2pt]{standalone}
  \usepackage{ponsbatle-tikz}
  \TCStandalonetrue
  \begin{document}
\fi

\TCFigure{htbp}{.98}{%
\begin{tikzpicture}[tc diagram,x=1in,y=1in]
  \path[use as bounding box] (0,0) rectangle (6.32,3.55);
  \node[tc title,anchor=west] at (.16,3.37) {Exceptional network};
  \coordinate (plant) at (1.25,3.05);
  \coordinate (w)     at (1.25,2.79);
  \coordinate (p)     at (.77,2.40);
  \coordinate (q)     at (1.00,1.98);
  \coordinate (h)     at (1.86,1.64);
  \coordinate (leaf1) at (.42,1.13);
  \coordinate (leaf2) at (.99,1.13);
  \coordinate (leaf3) at (1.95,1.13);

  \draw[tc edge] (plant) -- (w);
  \draw[tc edge,draw=tcBlue] (w) -- (p) -- (q) -- (leaf2)
                              (p) -- (leaf1);
  \draw[tc edge,draw=tcTeal] (w) -- (h) -- (leaf3);
  \draw[tc crossing,tc mark] (q) -- (h);
  \node[tc plant] at (plant) {};
  \node[tc fork] at (w) {};
  \foreach \v in {p,q}
    \node[tc fork,fill=tcBlue,draw=tcBlue] at (\v) {};
  \node[tc retic] at (h) {};
  \foreach \v/\colour in {1/tcBlue,2/tcBlue,3/tcTeal}{
    \node[tc leaf,fill=\colour,draw=\colour] at (leaf\v) {};
    \node[tc hanging taxon,text=\colour]
      at (leaf\v) {\v};
  }
  \node[tc text,anchor=east] at (1.13,2.84) {$w$};
  \node[tc text,text=tcBlue,anchor=east] at (.90,1.98) {$q$};
  \node[tc text,text=tcOrange,anchor=west] at (1.98,1.64) {$h$};
  \node[tc note,text=tcTeal,anchor=west,align=left] at (1.74,2.28)
    {forced\\target};
  \draw[tc arrow] (2.25,1.98) -- (2.65,1.98);

  \node[tc title,anchor=west] at (2.77,3.37) {Source $F$};
  \coordinate (sourcePlant) at (3.47,2.77);
  \coordinate (sourceFork)  at (3.47,2.32);
  \coordinate (sourceOne)   at (2.91,1.14);
  \coordinate (sourceTwo)   at (4.02,1.14);
  \draw[tc edge,draw=tcBlue]
    (sourcePlant) -- (sourceFork) -- (sourceOne)
    (sourceFork) -- (sourceTwo) coordinate[midway] (listSite);
  \node[tc plant,draw=tcBlue] at (sourcePlant) {};
  \node[tc fork,fill=tcBlue,draw=tcBlue] at (sourceFork) {};
  \node[tc ring,draw=tcOrange,fill=white,minimum size=7.3pt]
    at (listSite) {};
  \node[tc note,text=tcOrange,anchor=west] at (3.86,1.81) {list};
  \foreach \v/\lab in {sourceOne/1,sourceTwo/2}{
    \node[tc leaf,fill=tcBlue,draw=tcBlue] at (\v) {};
    \node[tc hanging taxon,text=tcBlue]
      at (\v) {\lab};
  }

  \node[tc title,anchor=west] at (4.76,3.37) {Target $T$};
  \coordinate (targetPlant) at (5.28,2.77);
  \coordinate (targetLeaf)  at (5.28,1.14);
  \draw[tc edge,draw=tcTeal] (targetPlant) -- (targetLeaf);
  \node[tc plant,draw=tcTeal] at (targetPlant) {};
  \node[tc ring,draw=tcOrange,fill=none,minimum size=11.6pt]
    at (targetPlant) {};
  \node[tc leaf,fill=tcTeal,draw=tcTeal] at (targetLeaf) {};
  \node[tc hanging taxon,text=tcTeal]
    at (targetLeaf) {3};
  \node[tc text,text=tcOrange,anchor=west] at (5.46,2.76) {site 0};
  \node[tc note,text=tcTeal,anchor=west,align=left] at (5.46,2.21)
    {only one\\outgoing arc};

  \draw[draw=tcRule] (.17,.77) -- (6.13,.77);
  \node[tc text,font=\sffamily\small\bfseries,anchor=west]
    at (.20,.51) {Flag};
  \node[tc text,anchor=west] at (1.57,.51) {$b=0$\enspace or\enspace $b=1$};
  \node[tc text,font=\sffamily\small\bfseries,anchor=west]
    at (3.12,.51) {Grafting record};
  \node[tc text,anchor=west] at (4.65,.51) {$(s_1,\beta_1)=(0,b)$};
  \node[tc note,text=tcMuted,anchor=west] at (.20,.20)
    {Grafting places $h$ on the same target stem for both values of $b$.};
\end{tikzpicture}%
}{%
\caption{Recovering the flag at an exceptional root. Both values of $b$ select the reticulation $h$ as $x$. To restore the crossing $q\to h$, grafting inserts $q$ on the marked arc of $F$ ending at leaf~2 and $h$ on the stem of $T$ leading to leaf~3. The graft gives the same underlying network $N$ in both cases. The bit $\beta_1=b$ at the selected site $s_1=0$ distinguishes $(N,0)$ from $(N,1)$.}
\label{fig:exception}
}
\TCFinishFigure

\section{Augmented words and ordered reticulation inputs}\label{sec:auxiliary}

Let $X$ be a totally ordered set of $n\geq 1$ labels and let
$0\leq r<n$. We use the word class $\mathcal C_{n-1,r}$ of
Pons and Batle~\cite[Definition~2]{PonsBatle2021}. Its alphabet is
$[n-1]=\{1,\ldots,n-1\}$. Exactly $r$ letters occur three times and
the others occur twice. If $m_i(u)$ counts letter $i$ in a prefix $u$,
the condition is
\[
   i<j \quad\Longrightarrow\quad
   m_i(u)=0\quad\hbox{or}\quad m_i(u)\geq m_j(u)
   \qquad\text{for every prefix }u .
\]
In particular, the tripled letters are $1,\ldots,r$. Equivalently, the
second occurrences come in the order $1,\ldots,n-1$, and the third
occurrences come in the order $1,\ldots,r$. To see necessity, when $j$
occurs for the second time every smaller letter must already have occurred
twice. An absent smaller letter would violate the prefix condition on first
appearing later. The same argument applies to the third occurrences once
the tripled letters have been identified from the full word. Conversely,
if $m_j(u)\geq2$, the occurrence of $j$ at that level was preceded by the
occurrence of every smaller letter at the same level. This gives the
prefix condition.

An \emph{augmented word} on $X$ is a word together with an ordered tuple
$\alpha=(\alpha_1,\ldots,\alpha_r)$ of distinct elements of $X$. Write
\[
   \mathcal C(X,r)=\mathcal C_{n-1,r}\times\operatorname{Inj}([r],X).
\]
We take $[0]=\varnothing$ and $\mathcal C_{0,0}$ to consist of the empty
word. The $(n)_r=n!/(n-r)!$ possible augmentations account for the
factor in Pons and Batle's conjectured cardinality~\cite[Conjecture~1]{PonsBatle2021}.
The augmentation is indexed by the third occurrences. The word
length is $2n+r-2$.

Let $\mathcal A(X,r)$ be the set of isomorphism classes of finite acyclic
directed multigraphs with all vertices reachable from a plant of indegree
zero and outdegree one. The other vertex types, specified by their
indegree and outdegree, are bifurcations $(1,2)$, reticulations $(2,1)$
and ordinary leaves $(1,0)$. There are $r$ reticulations. The
reticulations and the ordinary leaves together carry the labels of $X$
bijectively. The two incoming arc incidences of each reticulation have
distinct port numbers $0$ and $1$. These numbers also distinguish
parallel arcs. The outgoing arcs of a bifurcation form an unordered pair.
Parallel arcs and reticulation children of reticulations are permitted.
An isomorphism preserves all incidences, labels and port numbers. Thus
there are $n-r$ ordinary leaves. Balancing the indegrees and outdegrees
gives $n-1$ bifurcations and $2n+r-1$ arcs, including the stem from the
plant. On forgetting their decorations these multigraphs have type
$(n-1,n-1,r)$ in the notation of Lin, Liu and Liu~\cite[Definition~3.4]{LLL}.
Their decorated model orders the outgoing arcs of bifurcations as well as
the incoming arcs of reticulations, and labels roots and leaves separately.
Here the reticulations share a label set with the ordinary leaves. This
choice lets a crossing label move from a leaf to a reticulation in a graft.

\begin{proposition}\label{prop:word-auxiliary}
There is a bijection between $\mathcal C(X,r)$ and $\mathcal A(X,r)$.
\end{proposition}

\begin{proof}
A stack entry records the tail of an arc whose head is still to be
attached. Start with one entry, the plant. Process the letters of $w$
from left to right, as illustrated in Figure~\ref{fig:word}.
\begin{enumerate}
\item On the first occurrence of $i$, pop the top entry $u$, create a
bifurcation $v_i$, insert $u\to v_i$ and push $v_i$. Remember $v_i$.
\item On the second occurrence of $i$, push another entry $v_i$.
\item On the third occurrence of $i$, pop the two top entries. Attach
the lower of these two stack entries to port $0$ of a new reticulation
$h_i$ and the upper entry to port $1$. Label $h_i$ by $\alpha_i$ and push $h_i$.
\end{enumerate}
The stack has size one plus the number of seconds read minus the
number of thirds read. Before the $i$th third there have been at least
$i$ seconds, so both entries exist. The stack is always nonempty.
After the final letter attach the remaining entries, from bottom to top,
to new ordinary leaves carrying the labels in $X\setminus\{\alpha_1,
\ldots,\alpha_r\}$ in increasing order. The two entries for a bifurcation
supply its two outgoing arcs, even when both entries are used in a single
reticulation step. Every new arc goes from an existing vertex to a new
one. This proves the degree and acyclicity assertions for the constructed
multigraph.

For the inverse, read the incoming arc of each ordinary leaf in increasing
order of its label. To read an arc $e=(u,v)$, if $u$ is encountered for the
first time, mark $u$ as encountered and recursively read its incoming
arcs, in port order $0,1$ when $u$ is reticulate. Then record $e$ in all
cases. Every vertex has an ordinary leaf descendant. The outer loop
reads the unique input of each ordinary leaf, and recursive expansion
reads the inputs of each other vertex exactly once. Thus each arc is recorded once. The stem is
recorded first. Call this list the \emph{auxiliary arc order}. Omit the
stem from the word. Pair the two recorded outgoing arcs at each
bifurcation, and number the pairs by the order of the later member of
each pair. Write its number at both positions of a pair. At the outgoing
arc of the $i$th reticulation recorded, write $i$ and set $\alpha_i$ to
the reticulation label.

To check the inverse, regard the recursive calls as an ordered forest,
one rooted expression for each ordinary leaf. Its nodes are the recorded
arcs. The stem is a terminal node. The first outgoing arc read at a
bifurcation is a unary node with its incoming arc as operand. The other
outgoing arc is a terminal referring back to that bifurcation. An arc
out of a reticulation is a binary node with the two port operands in
order. The arc list is the postorder of this forest. In postfix
evaluation, a terminal supplies one operand, a unary node replaces the
last operand, and a binary node replaces the last two by one. Hence the
$i$th binary node requires at least $i$ bifurcation terminals in addition
to the stem before it can be evaluated. The $i$th reticulation output
therefore follows the second occurrence of $i$. The word read from the
graph has exactly the required second and third occurrences, and
evaluating it reproduces the arcs, ports and labels.

Conversely, from a word, these same postfix operations, with the stem
as initial terminal, build the ordered forest whose final expressions
are attached to the ordinary leaves. For each $i$ the unary occurrence
precedes its referring terminal in postorder. The two are incomparable
in the forest, since the terminal has no children and an ancestor follows
its descendants in postorder. Thus the unary occurrence is also encountered
first by the recursive reading of the constructed graph. The assigned
port numbers fix the order of both operands of every binary occurrence.
Reading the final expressions in leaf order consequently returns
$(w,\alpha)$.
\end{proof}

\ifdefined\TCFigure\else
  \documentclass[border=2pt]{standalone}
  \usepackage{ponsbatle-tikz}
  \TCStandalonetrue
  \begin{document}
\fi

\TCFigure{htbp}{.98}{%
\begin{tikzpicture}[tc diagram,x=1in,y=1in]
  \path[use as bounding box] (0,0) rectangle (6.32,2.95);
  \node[tc title,anchor=west] at (.16,2.78) {Stack after each letter};
  \node[tc title,anchor=west] at (4.30,2.78) {Ported auxiliary};

  \begin{scope}[every node/.append style={tc text,anchor=west,inner sep=0pt}]
    \node at (.20,2.49) {\textbf{Letter}};
    \node at (.94,2.49) {\textbf{Operation}};
    \node at (2.78,2.49) {\textbf{Stack}};
    \draw[draw=tcRule] (.16,2.34) -- (3.90,2.34);
    \foreach \height/\letter/\operation/\stackstate in {
        2.160/\mathit{start}/plant/{\rho},
        1.865/2/open fork $v_2$/{v_2},
        1.570/1/open fork $v_1$/{v_1},
        1.275/1/return to $v_1$/{v_1,v_1},
         .980/2/return to $v_2$/{v_1,v_1,v_2},
         .685/1/join at taxon 3/{v_1,h_3}}{
      \node at (.20,\height) {$\letter$};
      \node at (.94,\height) {\operation};
      \node at (2.78,\height) {$(\stackstate)$};
    }
    \draw[draw=tcRule] (.16,.52) -- (3.90,.52);
  \end{scope}
  \node[tc note,anchor=west] at (.17,.28) {The top of the stack is at the right.};

  \begin{scope}[shift={(5.10,2.38)},scale=1.13,name prefix=aux-]
    \TCPortedAuxiliary{0}{1}{}
    \node[tc text,left=5pt] at (plant) {$\rho$};
    \node[tc text,left=5pt] at (top) {$v_2$};
    \node[tc text,left=5pt] at (innerfork) {$v_1$};
  \end{scope}
  \node[tc text,anchor=center] at (5.08,.27) {$w=21121,\quad\alpha=(3)$};
\end{tikzpicture}%
}{%
\caption{Decoding $(21121,(3))$ on $X=\{1,2,3\}$. A first occurrence creates the corresponding bifurcation, and its second occurrence pushes that vertex onto the stack again. At the final letter, the third occurrence of~1, the older origin $v_1$ enters the new reticulation through port~0 and the newer $v_2$ through port~1. That reticulation receives taxon~3. The two remaining origins are attached, from the bottom of the stack, to the ordinary leaves~1 and~2.}
\label{fig:word}
}
\TCFinishFigure

\subsection{Cutting the auxiliary multigraph at a marked root arc}
Assume $n\geq2$. The unique child $w$ of the plant is a bifurcation.
If it had a second incoming arc, its other parent would be reachable
from $w$, contrary to acyclicity. A leaf at this position would give
$n=1$. Distinguish one of the two outgoing arc incidences of $w$.
These give two distinct flags on each isomorphism class. Indeed, each
ordinary leaf and its incoming arc are fixed by any automorphism.
Working backwards, once a vertex is fixed, each of its incoming arcs
is fixed, by uniqueness or by port number. This fixes every arc.

\begin{proposition}\label{prop:auxiliary-cut}
An auxiliary multigraph on $(X,r)$ with a distinguished outgoing arc of
$w$ is equivalently specified by the following data.
\begin{enumerate}
\item An ordered partition $X=X_R\sqcup X_O$ into two nonempty parts
and two multigraphs $R\in\mathcal A(X_R,i)$ and
$O\in\mathcal A(X_O,j)$.
\item A selection of $c=r-i-j\geq0$ distinct ordinary leaves of $O$,
written $s_1,\ldots,s_c$ in increasing label order, and a bit $\beta_k$
for each selected leaf.
\item A possibly empty list $L_e$ for each arc $e$ of $R$, indexed in
auxiliary arc order, including the stem. The lists together contain
each index $k\in[c]$ exactly once.
\end{enumerate}
\end{proposition}

\begin{proof}
Let $g=(w,v)$ be the distinguished arc, and let $I$ consist of $v$ and
all its descendants. Call an arc entering $I$ from outside, other than
$g$, a crossing. Each crossing head has precisely one crossing input. If $v$ is a crossing
head, its other input is $g$. Every other crossing head has an input on a
directed path in $I$ from $v$. Each crossing head is
therefore a reticulation. This includes the case in which the other
outgoing arc of $w$ is parallel to $g$.

To obtain the receiver $R$, retain the arcs with tail in $I$ and make
$g$ its temporary stem. Suppress every crossing head, now of indegree
and outdegree one. If consecutive heads are suppressed, record them in
order down the resulting arc, from tail to head. An arc ending at a
surviving reticulation retains the port number of its last constituent
arc. To obtain the donor $O$, take the arcs strictly below $w$ with
tail outside $I$, together with the other outgoing arc of $w$, using
$w$ as the temporary plant. Retain the crossing arcs and turn their
heads into ordinary leaves, preserving the labels there and erasing the
port numbers on those arcs. Retain all other labels and ports in their
respective pieces. Both pieces contain an ordinary leaf. In $R$ any
downward path reaching an original ordinary leaf provides one, and in
$O$ a path from the unchosen arm ends either at an exterior leaf or at a
crossing head. The $c$ leaves just created are the selected leaves
$s_k$. Record in $\beta_k$ the port formerly occupied by the
\emph{crossing} input. The ordered heads suppressed on receiver arc $e$
give $L_e$. In particular a head at the tip of $g$ is recorded as the
first index on the receiver stem.

For grafting, identify the two temporary plants as a new bifurcation
$w$ and add a new plant and stem above $w$. On every original arc $e$
of $R$, insert the selected donor leaves indexed by $L_e$, in list
order, as subdivision vertices. Each such vertex $s_k$ keeps its
original donor input and receives the new receiver input. Give its
donor input port $\beta_k$ and its receiver input port $1-\beta_k$.
Its outgoing arc continues along the subdivided receiver arc. At the
old head of $e$ preserve its old port, if any. Mark the first arc on the
path replacing the receiver stem, including when its head is a promoted
donor leaf.

All required degrees follow from subdivision and the promotion of the
selected leaves. After a path enters the receiver through a promoted
leaf it can only proceed along receiver paths, whose contractions are
paths in the acyclic graph $R$. Outside those paths the arcs belong to
$O$ or to the new top. Hence the graft is acyclic. The head of the
marked arc reaches every receiver vertex below $w$ and every promoted
leaf, and no other donor vertex. The cut therefore recovers precisely
the donor inputs of the promoted leaves as crossings. This proves both
inverse identities, also for a list on a stem, a list on an arc ending
at an ordinary leaf or an old reticulation, and parallel top arcs.
\end{proof}

\section{Selecting compatible root flags}\label{sec:bridge}

Fix a totally ordered set $X$ of $n\geq2$ labels and a reticulation count
$r$. Suppose a bijection between networks and auxiliaries is already given
on every proper nonempty subset of $X$, preserving the label set and the
reticulation count. We first match objects with a root flag. The issue is
that the two flags of one physical network can give two different underlying
auxiliaries. We resolve this by allowing the reversal of a single crossing bit.

\subsection{The marked correspondence and its distinguished bit}

Write $P$ and $A$ for the sets of flagged objects over
$\mathcal{TC}(X,r)$ and $\mathcal A(X,r)$, respectively, up to isomorphism.
On either side $\tau$ changes the root flag of the same object; use subscripts
$\tau_P,\tau_A$ when necessary. The two physical flags are the literal bits
$0,1$. The two auxiliary flags are distinct arc incidences even on
isomorphism classes, as shown in Section~\ref{sec:auxiliary}. In particular
this holds when the two top arcs are parallel.

Apply the smaller bijections to the physical source $F$ and target $T$,
obtaining the auxiliary receiver $R$ and donor $O$, respectively.
The names refer to the auxiliary graft. The arcs of $R$ receive the
insertions, and the leaves of $O$ supply their labels. The following
correspondences send the entry of each rank on the left to the entry
of the same rank on the right. Counts are for a piece with $m$ labels
and $i$ reticulations.
\[
\begin{array}{lll}
\toprule
 \text{physical piece and order}& \text{auxiliary piece and order}&\text{count}\\
\midrule
 F:\ \text{tree arcs in tree-arc order}&R:\ \text{all arcs in auxiliary arc order}&2m+i-1\\
 T:\ \text{free sites in free-site order}&O:\ \text{ordinary leaves by label}&m-i\\
\bottomrule
\end{array}
\]
Transfer the lists and their bits by these ranks and graft the auxiliary. Denote the
resulting flagged map by $\Phi:P\longrightarrow A$. Propositions~\ref{prop:physical-cut} and~\ref{prop:auxiliary-cut}, together
with invertibility of the smaller bijections, show that $\Phi$ is a
bijection. It preserves the number of marks of the chosen cut.

For a cut with at least one mark define $J_P$ by reversing the bit of the
\emph{first selected free site} of $T$ and grafting back with all other data
fixed. Define $J_A$ by reversing the bit of the \emph{least marked leaf
label} of $O$ and grafting back. The two pivots correspond: the increasing
list of selected site ranks maps to the increasing list of selected donor
labels. Thus
\begin{equation}\label{eq:pivot-intertwining}
                 \Phi J_P=J_A\Phi .
\end{equation}
The selected sites, marks and ordered lists used to locate the pivot are
unchanged by its bit reversal. Each $J$ is therefore an involution, free
on flagged isomorphism classes by uniqueness of the cut data. In the full
auxiliary $J_A$ simply exchanges the two incoming port numbers at the
reticulation carrying this label. Incidences and the distinguished root arc
are transported through that exchange. This last convention matters when
the distinguished arc itself receives the other port number.
Figure~\ref{fig:turn} depicts the two pivot operations.

\ifdefined\TCFigure\else
  \documentclass[border=2pt]{standalone}
  \usepackage{ponsbatle-tikz}
  \TCStandalonetrue
  \begin{document}
\fi

\TCFigure{htbp}{.97}{%
\begin{tikzpicture}[tc diagram,x=1in,y=1in]
  \path[use as bounding box] (0,0) rectangle (6.32,4.20);
  \node[tc title,anchor=west] at (.17,4.02) {Bit 1 in the target};
  \node[tc title,anchor=west] at (3.78,4.02) {Bit 0 in the target};

  \begin{scope}[shift={(1.43,3.80)},scale=.73,name prefix=before-]
    \TCPhysicalTriangle{1}{3}{2}
  \end{scope}
  \begin{scope}[shift={(4.88,3.80)},scale=.73,name prefix=after-]
    \TCPhysicalTriangle{3}{1}{2}
  \end{scope}
  \node[tc text,align=center,anchor=center] at (3.15,3.32)
    {Exchange the two\\target continuations};
  \draw[tc arrow,<->,draw=tcOrange] (2.17,2.94) -- (4.13,2.94);

  \foreach \column in {1.43,4.88}{
    \draw[tc arrow] (\column,2.33) -- (\column,2.05);
    \node[tc text,anchor=west,xshift=7pt,text=tcMuted] at (\column,2.20) {$\Phi$};
  }

  \begin{scope}[shift={(1.43,1.90)},scale=.82,name prefix=left-aux-]
    \TCPortedAuxiliary{1}{0}{draw=tcBlue,very thick,tc mark}
  \end{scope}
  \begin{scope}[shift={(4.88,1.90)},scale=.82,name prefix=right-aux-]
    \TCPortedAuxiliary{0}{1}{draw=tcBlue,very thick,tc mark}
  \end{scope}
  \node[tc text,align=center,anchor=center] at (3.15,1.56)
    {Exchange the two\\ports at taxon 3};
  \draw[tc arrow,<->,draw=tcOrange] (2.17,1.22) -- (4.13,1.22);
  \node[tc text,anchor=center] at (1.43,.25) {$(12121,(3))$};
  \node[tc text,anchor=center] at (4.88,.25) {$(21121,(3))$};
\end{tikzpicture}%
}{%
\caption{The pivot bit in both models. In the top row the right-hand branch with private leaf~2 is the source. Toggling the crossing exchanges leaf~1 with the continuation to the common leaf~3; the parents of the reticulation stay in place. The vertical arrows transport the flagged cuts. In the bottom row the arrowhead marks the flagged arm, which leads directly to the diamond. Exchanging the two input ports at taxon~3 changes the word from $12121$ to $21121$. The annotation remains $(3)$.}
\label{fig:turn}
}
\TCFinishFigure

The property of having no marks is independent of the flag on either side.
For a root with two selectable arms, let $C_0,C_1$ be the descendant cones
of their heads, including the heads. Suppose the cones intersect. Follow
a path starting with the other arm to a vertex in the chosen cone, and take
its first arc entering that cone. This is a crossing, allowing the other
top arc itself on the auxiliary side. Conversely, an exterior entry distinct
from the chosen arm lies on a path starting with the other arm: after using
the chosen arm a path cannot leave its cone. Its head belongs to both
cones. This proves the assertion for ordinary physical roots and for all
auxiliary roots. At an exceptional physical root the planted site is marked
for both literal flags. Consequently the marked and unmarked sectors are
stable under their respective flag changes. The single-bit involutions
preserve the marked sector.

\subsection{The physical phase}

All phases take values in $\{0,1\}$, and $\oplus$ denotes addition
modulo two. For an unmarked physical cut, set $p(N,b)=0$ if the
smallest leaf label lies in $X_F$, and $p(N,b)=1$ if it lies in $X_T$.
Switching the flag interchanges $X_F$ and $X_T$, so
$p(N,1-b)=1-p(N,b)$.

At an exceptional physical root put $p(N,b)=b$. Its least selected site is
the plant. The bit at this site stores precisely $b$ and does not change
the network upon regrafting. Thus both $\tau_P$ and $J_P$ take the phase
to its complement. At an ordinary marked root the plant is absent from the
selected set. The bit reversal preserves that set, so both $J_P$ and $\tau_P$
stay in the sector of ordinary marked flags.

In this sector form an undirected multigraph whose vertices are flagged
isomorphism classes and whose edges are the pairs of $\tau_P$ and of $J_P$,
retaining their two colours. Every vertex has exactly one edge of each
colour, and neither edge is a loop. Each component is consequently an even
alternating cycle, allowing a pair of vertices joined by both colours.
In particular, the parity of the length of a walk between two fixed flags
is independent of the walk.

We fix the origin of each such component as its least \emph{complete flag}.
For definiteness, number the vertices of each physical network from zero
in the intrinsic order of Section~\ref{sec:physical-cut}. Its key is the
lexicographically ordered pair consisting of the sorted list of numbered
arcs and the sorted list of pairs (leaf number, leaf label). Compare flags
by this key and then by their literal flag bits. The key recovers the
labelled graph, hence gives a total order on isomorphism classes. Let $p$
be the parity of the length of a path from the origin. This construction
gives
\begin{equation}\label{eq:physical-phase}
 p(\tau_P x)=1-p(x),\qquad p(J_P x)=1-p(x)
\end{equation}
where the second identity is restricted to marked flags.

The component search involves only physical objects. More precisely, for
each reticulation $h$ contract the triple consisting of $h$ and its parents,
deleting only the two arcs from those parents to $h$ and retaining all
remaining arc incidences, including loops and parallel arcs. The triples
are disjoint by the tree-child condition. Each contracted triple has two
incoming and three outgoing incidences. Once the incoming incidences
identify its two parent positions, a realization assigns its three outgoing
incidences to the two parents and to $h$. Fixing one representative of this
contracted graph gives at most $6^r$ assignments, whether or not it has
automorphisms. At an ordinary marked root $J_P$ interchanges the tree
child of the selected crossing head with the other child of its surviving
target parent. This follows by performing the two grafts with the same
source, target and lists and the two choices at that site. The material
target branch is retained; its literal flag bit is recomputed in the
grafted network, since the ordering of the top children can change.
The operation permutes two
outgoing incidences at this one contracted triple and preserves the contracted
graph. Changing the flag also preserves it. The physical component thus has
at most $2\cdot6^r$ flags, and computing $p$ within it needs no calls to the
bijection on other objects of the current size.

\subsection{The auxiliary phase from the two cuts}

For an unmarked cut at arm $e$ of an auxiliary $Q$, let $(R,O)$ be
the resulting pieces. Their label sets $X_R$ and $X_O$ partition all
labels of $Q$, including the reticulation labels. Set $a(Q,e)=0$ if
the smallest label lies in $X_R$, and $a(Q,e)=1$ if it lies in $X_O$.
Switching the arm interchanges the two sets and hence reverses the phase.
Since the smaller bijections preserve label sets, $a(\Phi x)=p(x)$
in the unmarked sector.

Suppose now that both root arms have marks, and temporarily denote them
by $e_0$ and $e_1$. For each $i\in\{0,1\}$, let $m_i$ be the least
marked label in the cut at $e_i$, and let $b_i$ be the port number of
the exterior entry at the reticulation labelled $m_i$. Both cuts are
taken in the same auxiliary $Q$. Define
\begin{equation}\label{eq:auxiliary-phase}
a(Q,e_i)=
\begin{cases}
  b_i,                     & \text{if } m_i=m_{1-i},\\
  b_0\oplus b_1,           & \text{if } m_i<m_{1-i},\\
  1\oplus b_0\oplus b_1,   & \text{if } m_i>m_{1-i}.
\end{cases}
\end{equation}
The phase assigned to each arm is independent of the temporary numbering.

If $m_0=m_1$, the two exterior entries at the common reticulation are
distinct incidences. Indeed, an entry exterior to both cones would have a
tail outside their union. Every vertex except the plant and the top
bifurcation is in that union. The plant points to the bifurcation, and
each outgoing arc of the bifurcation is the distinguished, hence excluded,
arc for its own cut. Thus $b_0\ne b_1$, including for two parallel top
arcs. Switching the root flag now complements the first clause of
\eqref{eq:auxiliary-phase}; it reverses the strict comparison in the
second clause.

Under $J_A$ applied at $e_i$ the two cones and their exterior incidences
are unchanged as unported incidences, with the flags transported as above.
The marked label sets and $m_0,m_1$ consequently stay fixed. If the minima
differ, just $b_i$ among the two displayed bits changes. If they agree,
both bits change. In either case
\begin{equation}\label{eq:auxiliary-phase-switch}
 a(\tau_A y)=1-a(y),\qquad a(J_A y)=1-a(y)
\end{equation}
with the second identity again restricted to marked flags.

\subsection{Correction and descent}

\begin{lemma}[Descent by a single bit]\label{lem:bit-descent}
Let $P,A$ be two sets with free flag involutions $\tau_P,\tau_A$ and
corresponding marked sectors stable under these involutions. Suppose
$\Phi:P\to A$ is a bijection taking each sector onto its counterpart.
Suppose the marked sectors carry involutions $J_P,J_A$ intertwined by
$\Phi$. Let $p,a$ be phases complemented by their respective $\tau$ on
all flags and by their respective $J$ on marked flags. If $a\Phi=p$ on
unmarked flags, then a bijection $P/\tau_P\to A/\tau_A$ is given by
choosing the physical flag $x$ of phase zero, mapping it to
\[
 G(x)=
 \begin{cases}
     \Phi(x), &x\text{ unmarked},\\
     J_A^{\,p(x)\oplus a(\Phi x)}\Phi(x), &x\text{ marked},
 \end{cases}
\]
and forgetting its flag.
\end{lemma}

\begin{proof}
Define $G$ by the displayed formula on all flags. In the marked sector set
$d(x)=p(x)\oplus a(\Phi x)$. Intertwining makes $d(J_Px)=d(x)$,
because both summands are complemented. Thus $G$ maps each $J_P$-pair
bijectively to the $J_A$-pair that is its image under $\Phi$, using the
same exponent on both members. Distinct pairs have disjoint images and
exhaust the marked sector, since $\Phi$ is a bijection. On the unmarked
sector $G=\Phi$. Everywhere $a(Gx)=p(x)$. In particular $G$ restricts to
a bijection of phase-zero flags. Each flag orbit under its own $\tau$ has
exactly one such representative, proving the claim. Explicitly, on a marked
flag $y$,
\[
 G^{-1}(y)=J_P^{\,a(y)\oplus p(\Phi^{-1}y)}\Phi^{-1}(y).
\]
This proof only uses intertwining for $J$. Neither commuting $J$ with
$\tau$ within a model nor intertwining the two flag changes by $\Phi$
is needed.
\end{proof}

\ifdefined\TCFigure\else
  \documentclass[border=2pt]{standalone}
  \usepackage{ponsbatle-tikz}
  \TCStandalonetrue
  \begin{document}
\fi

\TCFigure{htbp}{.99}{%
\begin{tikzpicture}[tc diagram,x=1in,y=1in,
    arm change/.style={tc edge,draw=tcBlue},
    bit toggle/.style={tc crossing},
    phase box/.style={tc text,rounded corners=3pt,draw=tcInk,line width=.85pt,
      minimum height=.29in,minimum width=.76in,fill=white},
    phase zero/.style={phase box,fill=tcInk,text=white}]
  \path[use as bounding box] (0,0) rectangle (6.32,2.95);
  \node[tc title,anchor=west] at (.16,2.78) {Six physical flags};
  \node[tc note, anchor=west] at (.16,2.52)
    {(source leaf, opposite private leaf; common leaf)};
  \node[tc title,anchor=west] at (3.54,2.78) {Four auxiliary flags};
  \node[tc note, anchor=west] at (3.54,2.52) {(word, head of flagged arm)};

  \node[phase zero] (p213) at (1.71,2.14) {$(2,1;3)$};
  \node[phase box]  (p231) at ( .61,1.76) {$(2,3;1)$};
  \node[phase zero] (p321) at ( .61, .94) {$(3,2;1)$};
  \node[phase box]  (p312) at (1.71, .56) {$(3,1;2)$};
  \node[phase zero] (p132) at (2.81, .94) {$(1,3;2)$};
  \node[phase box]  (p123) at (2.81,1.76) {$(1,2;3)$};
  \foreach \a/\b in {p213/p231,p321/p312,p132/p123}
    \draw[bit toggle] (\a) -- (\b);
  \foreach \a/\b in {p231/p321,p312/p132,p123/p213}
    \draw[arm change] (\a) -- (\b);

  \begin{scope}[phase box/.append style={minimum width=1in}]
    \node[phase box]  (beforeH) at (4.09,1.97) {$(12121,h)$};
    \node[phase zero] (afterH)  at (5.63,1.97) {$(21121,h)$};
    \node[phase box]  (afterV)  at (5.63, .74) {$(21121,v)$};
    \node[phase zero] (beforeV) at (4.09, .74) {$(12121,v)$};
    \draw[bit toggle] (beforeH) -- (afterH) (afterV) -- (beforeV);
    \draw[arm change] (afterH) -- (afterV) (beforeV) -- (beforeH);
  \end{scope}

  \draw[arm change] (.17,.16) -- (.45,.16);
  \node[tc note,anchor=west] at (.54,.16) {change arm};
  \draw[bit toggle] (1.76,.16) -- (2.06,.16);
  \node[tc note,anchor=west] at (2.16,.16) {toggle bit};
  \node[phase zero,minimum width=.16in,minimum height=.15in,
    rounded corners=1.2pt] at (3.53,.16) {};
  \node[tc note,anchor=west] at (3.74,.16) {sign zero};
\end{tikzpicture}%
}{%
\caption{The two sign computations for the example in Figure~\ref{fig:turn}. On the left each triple gives the two private leaves in source--target order, followed by the common leaf. A solid edge exchanges the first two entries and a dashed edge exchanges the last two. On the right each word carries annotation $(3)$; the selected arm ends at the reticulation $h$ or at the other bifurcation $v$. The source flag $(2,1;3)$ initially maps to $(12121,h)$ and, after correction, to $(21121,h)$. The sign-preserving correspondence matches the two ends of each dashed edge with the two ends of its transported dashed edge. The two displayed components may have different sizes.}
\label{fig:orbits}
}
\TCFinishFigure

Figure~\ref{fig:orbits} illustrates the distinction between the two kinds of
pairs in Lemma~\ref{lem:bit-descent}.

\begin{proof}[\bfseries\itshape Proof of Theorem~\ref{thm:main}]
Induct on $|X|$. For $|X|=1$ the only network is a stem ending at its
labelled leaf, and its word and annotation are empty. For a larger set take
the prescribed boundary maps of Section~\ref{sec:boundaries} whenever
$r=0$ or $r=|X|-1$. For $0<r<|X|-1$, both pieces of either cut have
nonempty proper label sets. The induction hypothesis and
Proposition~\ref{prop:word-auxiliary} identify networks with auxiliaries
on these smaller sets. They therefore define the flagged bijection $\Phi$
used above.

To encode, take the physical flag of phase zero and apply $\Phi$. If the cut
is marked and the resulting flag has phase one, reverse the auxiliary pivot
bit. Forget the flag and read the augmented word. To decode, construct its
auxiliary, take its flag of phase zero and apply $\Phi^{-1}$. If the cut is
marked and the resulting flag has phase one, reverse the physical pivot bit
and forget the flag. On unmarked cuts each transport already preserves
the phase. Lemma~\ref{lem:bit-descent} makes the two operations inverse.
This completes the induction. Figure~\ref{fig:example} follows the
encoding through two successive cuts.
\end{proof}

\section{Reading the code and bounding the search}\label{sec:evaluation}

\subsection{The boundary maps and a worked example}\label{sec:boundaries}
For a tree, take the auxiliary multigraph to be the tree itself, carrying
its original leaf labels. The inverse reading in Proposition~\ref{prop:word-auxiliary}
visits leaves in increasing order and reads the new portion of the path
to each leaf from top to bottom. It pairs the two outgoing arcs of each
bifurcation and numbers the pairs by their second appearance. More
explicitly, when the leaf of rank $j+1$ is visited, the first new arc
leaves a previously visited bifurcation by its second outgoing arc. All
subsequent new arcs leave newly reached vertices. That bifurcation thus
receives index $j$, the index assigned by the path construction of Pons and
Batle~\cite[Proposition~3]{PonsBatle2021}. The annotation is empty.

When $r=n-1$, deleting the reticulation inputs leaves $n$ components.
Each contains at least one leaf by the tree-child condition, so each
contains exactly one and is a path. Give the root path index zero and
process it from its top to its leaf. On first encountering a parent of
an unnumbered reticulation, reserve a position in the word. At the second
parent, give the reticulation the next index, enter this index at both
parent positions and append its path to a first-in, first-out queue.
Take the paths in queue order. On removing a nonroot path from the queue,
write the index of its head before processing its reticulation parents
along the path. This writes the third copy when the path is opened. Of the two parents, the second is the later one in the
order by path index and then by depth. By induction the queue therefore
uses the indexing of Fuchs, Yu and Zhang~\cite[Proposition~2]{FYZ}. In
their Figure~5, for example, the path blocks are
$21312\mid13\mid2\mid3$. Put the terminal leaf label of path $j$ in
$\alpha_j$ for $j>0$. The one omitted label belongs to the root path.

Conversely, an occurrence of letter $j$ among its first two copies creates
a parent along the current path and sends its second outgoing arc to the
head of path $j$. The third copy of $j$ ends the preceding path with its
prescribed leaf and starts path $j$ at that head. Attach the final leaf
after the last letter. The boundary bijection in~\cite{FYZ} gives validity
and inversion on unlabelled networks; the terminal labels lift both
directions to $X$. With integer vertex indices, adjacency lists and
$X=[n]$, each arc or letter takes constant time in either direction, so the
endpoint takes $\Theta(n)$ time. It uses no phase search.

\paragraph{An interior example.}
Take a three-leaf network whose two upper arms have respective private
leaves 1 and 2, and whose common reticulation has child 3.
The phase-zero physical flag has source $\{2\}$ and target $\{1,3\}$.
The target cherry contributes its second child at site 1. Transporting
these data first yields $(12121,(3))$. The marked auxiliary has phase one;
interchanging the two ports at taxon~3 gives $(21121,(3))$, the output.
Now embed this entire three-leaf network as the target of an outer cut
with source leaf 4, as in Figure~\ref{fig:example}. The two ordinary leaf
labels of its auxiliary are 1 and 2. Thus free site 1 of the physical target
corresponds to donor leaf 2. The outer step gives
\[
 (13212312,(3,2))\ \longmapsto\ (32112132,(3,2)).
\]
Both corrections are independently recovered when decoding the final pair.
\ifdefined\TCFigure\else
  \documentclass[border=2pt]{standalone}
  \usepackage{ponsbatle-tikz}
  \TCStandalonetrue
  \begin{document}
\fi

\TCFigure{htbp}{.99}{%
\begin{tikzpicture}[tc diagram,x=1in,y=1in,
    field/.style={tc text,font=\sffamily\small\bfseries,anchor=west},
    value/.style={tc text,anchor=west}]
  \path[use as bounding box] (0,0) rectangle (6.32,3.34);
  \node[tc title,anchor=west] at (.16,3.16) {Network with two reticulations};
  \node[tc title,anchor=west] at (3.27,3.16) {Recursive encoding};

  \coordinate (plant) at (1.50,2.85);
  \coordinate (w)     at (1.50,2.56);
  \coordinate (u)     at (.64,2.07);
  \coordinate (m)     at (2.12,2.10);
  \coordinate (g)     at (1.37,1.73);
  \coordinate (p)     at (2.57,1.41);
  \coordinate (q)     at (1.61,1.29);
  \coordinate (h)     at (2.06,.89);
  \coordinate (leaf1) at (2.81,.57);
  \coordinate (leaf2) at (1.38,.57);
  \coordinate (leaf3) at (2.06,.57);
  \coordinate (leaf4) at (.47,.57);

  \draw[tc edge] (plant) -- (w);
  \draw[tc edge,draw=tcBlue] (w) -- (u) -- (leaf4);
  \draw[tc edge,draw=tcTeal]
    (w) -- (m) -- (g) -- (q) -- (leaf2)
    (m) -- (p) -- (leaf1)
    (q) -- (h) -- (leaf3)
    (p) -- (h);
  \draw[tc crossing,tc mark] (u) -- (g);

  \node[tc plant] at (plant) {};
  \node[tc fork] at (w) {};
  \node[tc fork,draw=tcBlue,fill=tcBlue] at (u) {};
  \foreach \v in {m,p,q}
    \node[tc fork,draw=tcTeal,fill=tcTeal] at (\v) {};
  \foreach \v in {g,h}
    \node[tc retic] at (\v) {};
  \node[tc text,text=tcOrange,anchor=east] at (1.23,1.59) {$g$};
  \node[tc text,text=tcOrange,anchor=west] at (2.19,.90) {$h$};
  \foreach \v/\colour in {1/tcTeal,2/tcTeal,3/tcTeal,4/tcBlue}{
    \node[tc leaf,fill=\colour,draw=\colour] at (leaf\v) {};
    \node[tc hanging taxon,text=\colour]
      at (leaf\v) {\v};
  }
  \node[tc note,anchor=west,text=tcMuted] at (.17,.14)
    {The dashed arc enters the upper reticulation $g$.};

  \node[field,text=tcBlue] at (3.30,2.79) {Source};
  \node[value] at (4.41,2.79) {the single leaf 4};
  \node[field,text=tcTeal] at (3.30,2.44) {Target};
  \node[value] at (4.41,2.44) {$(21121,(3))$};
  \draw[draw=tcRule] (3.27,2.20) -- (6.13,2.20);
  \node[field] at (3.30,1.95) {Marked leaf};
  \node[value] at (4.41,1.95) {2 (second ordinary leaf)};
  \node[field] at (3.30,1.61) {Before toggle};
  \node[value] at (4.65,1.61) {$(13212312,(3,2))$};
  \draw[tc arrow,draw=tcOrange] (4.71,1.37) -- (4.71,1.12);
  \node[tc note,anchor=west,text=tcOrange] at (4.90,1.25) {toggle the port of 2};
  \draw[draw=tcRule] (3.27,.98) -- (6.13,.98);
  \node[field] at (3.30,.72) {Final code};
  \node[value] at (4.65,.72) {$(32112132,(3,2))$};
\end{tikzpicture}%
}{%
\caption{A recursive example with $(n,r)=(4,2)$. The physical flag of sign zero cuts the dashed arc into $g$. Its source is leaf~4. Suppressing $g$ gives the target from Figure~\ref{fig:cut} before its own cut, with private leaves~1 and~2 and common leaf~3. Its recursive code is $(21121,(3))$. At the outer cut the free site has rank~1 and bit~1, so the promoted taxon is~2, the second ordinary leaf in that target's auxiliary. Toggling its port yields $(32112132,(3,2))$. Decoding recovers both reticulations, the four leaf labels and the original attachments.}
\label{fig:example}
}
\TCFinishFigure

\subsection{One representative per network}
In an ordinary marked component let $2m$ be its number of flags.
The two involutions $\tau_P,J_P$ supply alternating edges. Each flag and
its partner under $\tau_P$ have opposite phases. Thus there are $m$
underlying networks and the flags of either phase represent each one
exactly once. Starting at $x$, iterate $J_P\tau_P$. One circuit of
length $m$ visits precisely the phase class of $x$. To evaluate $p(x)$
with the normalization of Section~\ref{sec:bridge}, retain the least
network key met in this circuit and the flag bit $b$ with which it was
visited. The least complete flag has the same network and flag bit zero.
Consequently $p(x)=b$. This gives exactly the same word as traversing the
full alternating component.

At most $6^r$ network keys are inspected at a single cut. The entire
recursion has at most $2n-1$ calls since its two child label sets are
disjoint and nonempty. The total number of network keys inspected in
marked searches is bounded by
\[
              H(r)=\sum_{k=1}^r 6^k=\frac{6(6^r-1)}5.
\]
Indeed, if a cut has $c\ge1$ crossings, the two reticulation counts sum
to $r-c$, while an unmarked cut consumes no search. Induction uses
$H(i)+H(j)\le H(i+j)$, with $H(0)=0$. This counts orbit steps; each step
also requires work on the network. The number of actual bit corrections
over the recursion is at most $r$, since a call that corrects a bit
removes at least one reticulation from the two recursive budgets.

\begin{corollary}\label{cor:running-time}
With integer-indexed adjacency lists and leaf labels in $[n]$, the bijection
and its inverse can be evaluated in $O(n6^r)$ time. For each fixed $r$,
the optimal running time is therefore $\Theta(n)$.
\end{corollary}
\begin{proof}
In either graph, a root split is unmarked exactly when both outgoing arcs
of the top bifurcation are bridges after arc directions are forgotten.
One bridge search thus identifies the entire upper tree of unmarked splits.
Its pieces can be joined by pointers and the output written once.
Each marked cut consumes a reticulation and starts at most two further
scans, for a total of $O(n(r+1))$ time. Each orbit step scans the arcs
to cut and regraft, and uses component minima and preorder ranks to
build the numbered network key, all in $O(n)$ time.
The $H(r)$ bound therefore gives $O(n(r+1+H(r)))=O(n6^r)$ in either
direction. Writing the explicit output takes $\Omega(n)$ time.
\end{proof}

The reference implementation checks the two full compositions by generating
networks from terminal components and words from their occurrence conditions
independently. For $n=4$ the numbers of objects checked on each side, in
increasing $r$, are $15,228,1272,2544$. Independent generation on
both sides also gives $2{,}805$ objects at $(n,r)=(5,1)$ and $30{,}300$
at $(5,2)$, with both compositions checked on every object.
\subsection{Computing the physical phase on a small network}
\label{sec:kernel-phase}

In Section~4.2 we chose the least flag in each ordinary marked component
using the full network (the \emph{full-network normalization}), and we
now show how to choose the origin on a reduced network whose size depends
only on the number of reticulations. At an exceptional root, use the flag
bit. At an ordinary root, temporarily contract each reticulation together
with its two parents into a single vertex. Call the two arms of the top
bifurcation and the three outgoing arcs of each contracted vertex the
\emph{wires}. Starting along each wire, follow both branches at every
ordinary bifurcation until each path reaches a leaf or an incoming port
of a contracted vertex. This gives $3r+2$ rooted trees with disjoint
interiors and $2r$ port ends in total. Perform the following reduction
once, before the orbit search. Figure~\ref{fig:kernel} shows which leaf
witnesses survive and why the rank of the selected site can change.

Replace each tree without ports by its least leaf. In a tree with $t>0$
ports, preserve the binary tree connecting its ports. Each of its $2t-1$
segments, counting the stem, may carry a chain of bifurcations with ordinary
leaf subtrees on the side. If the chain is nonempty, replace it by one
bifurcation with a single side leaf bearing the least label among all these
side subtrees. Restore the reticulations and their parents in their original
incidences and standardize the retained labels in increasing order. Write
$K(N)$ for the resulting network. If $b$ wire trees contain ports, the number
of retained leaves is at most
\[
  (3r+2-b)+(4r-b)=7r+2-2b.
\]
For an ordinary root with crossings both upper arms lead to ports, so this
bound is at most $7r-2$.
\ifdefined\TCFigure\else
  \documentclass[border=2pt]{standalone}
  \usepackage{ponsbatle-tikz}
  \TCStandalonetrue
  \begin{document}
\fi

\TCFigure{htbp}{.95}{%
\begin{tikzpicture}[tc diagram,x=1in,y=1in,
    side branch/.style={tc edge,draw=tcTeal,line width=1.45pt},
    port-free branch/.style={tc edge,draw=tcBlue,line width=1.45pt}]
  \path[use as bounding box] (0,0) rectangle (6.32,3.55);
  \node[tc title,anchor=west] at (.16,3.36) {Original network};
  \node[tc title,anchor=west] at (3.72,3.36) {Reduced network};
  \node[tc note,anchor=west] at (.16,3.10) {6 leaves};
  \node[tc note,anchor=west] at (3.72,3.10) {4 leaves};

  \foreach \reduced in {0,1}{
    \begin{scope}
      \ifnum\reduced=0\relax
        \coordinate (plant) at (1.63,3.08);
        \coordinate (w) at (1.63,2.77);
        \coordinate (a) at (1.12,2.45);
        \coordinate (b) at (1.03,2.03);
        \coordinate (p) at (1.39,1.56);
        \coordinate (q) at (2.48,1.56);
        \coordinate (h) at (1.96,1.13);
        \coordinate (u) at (.99,1.13);
        \coordinate (l1) at (2.59,.74);
        \coordinate (l2) at (.50,.74);
        \coordinate (l3) at (1.96,.74);
        \coordinate (l4) at (.78,.74);
        \coordinate (l5) at (.20,1.25);
        \coordinate (l6) at (1.24,.74);
        \foreach \from/\to in {a/l5,a/b,b/l2,b/p}
          \draw[side branch] (\from) -- (\to);
        \foreach \from/\to in {p/u,u/l4,u/l6}
          \draw[port-free branch] (\from) -- (\to);
      \else
        \coordinate (plant) at (4.95,3.08);
        \coordinate (w) at (4.95,2.77);
        \coordinate (a) at (4.39,2.28);
        \coordinate (p) at (4.48,1.56);
        \coordinate (q) at (5.79,1.56);
        \coordinate (h) at (5.17,1.13);
        \coordinate (l1) at (5.93,.74);
        \coordinate (l2) at (3.82,.74);
        \coordinate (l3) at (5.17,.74);
        \coordinate (l4) at (4.40,.74);
        \foreach \child in {l2,p}
          \draw[side branch] (a) -- (\child);
        \draw[port-free branch] (p) -- (l4);
      \fi
      \foreach \from/\to in {plant/w,w/q,p/h,h/l3,q/l1}
        \draw[tc edge] (\from) -- (\to);
      \draw[tc edge,tc mark] (w) -- (a);
      \draw[tc crossing,tc mark] (q) -- (h);

      \node[tc plant] at (plant) {};
      \foreach \v in {w,p,q}
        \node[tc fork] at (\v) {};
      \node[tc fork,fill=tcTeal,draw=tcTeal] at (a) {};
      \node[tc retic] at (h) {};
      \node[tc text,anchor=west,text=tcOrange,xshift=7pt] at (h) {$h$};
      \ifnum\reduced=0\relax
        \node[tc fork,fill=tcTeal,draw=tcTeal] at (b) {};
        \node[tc fork,fill=tcBlue,draw=tcBlue] at (u) {};
        \def\leafcolours{1/tcInk,2/tcTeal,3/tcInk,4/tcBlue,5/tcTeal,6/tcBlue}
      \else
        \def\leafcolours{1/tcInk,2/tcTeal,3/tcInk,4/tcBlue}
      \fi
      \foreach \taxon/\colour in \leafcolours{
        \node[tc leaf,fill=\colour,draw=\colour] at (l\taxon) {};
        \node[tc hanging taxon,text=\colour] at (l\taxon) {\taxon};
      }
    \end{scope}
  }

  \draw[tc arrow] (2.86,1.66) -- (3.48,1.66);
  \draw[draw=tcRule,line width=.6pt] (.16,.41) -- (6.13,.41);
  \node[tc note,text=tcTeal,anchor=west] at (.16,.19) {Side leaves 5 and 2};
  \draw[tc arrow,draw=tcTeal] (1.72,.19) -- (1.98,.19);
  \node[tc text,text=tcTeal,anchor=west] at (2.08,.19) {\textbf{2}};
  \node[tc note,text=tcBlue,anchor=west] at (3.07,.19) {Port-free cherry 4 and 6};
  \draw[tc arrow,draw=tcBlue] (5.02,.19) -- (5.28,.19);
  \node[tc text,text=tcBlue,anchor=west] at (5.38,.19) {\textbf{4}};
\end{tikzpicture}%
}{%
\caption{Reducing six leaves to four. The green segment keeps the smaller of its two side leaves,~2. The blue cherry contains no port and keeps leaf~4. The arrowhead on the left arm marks the target in both networks. The dashed crossing still enters the same reticulation $h$, although its free site in the cut changes from rank~3 to rank~2.}
\label{fig:kernel}
}
\TCFinishFigure

\begin{proposition}\label{prop:kernel-phase}
Normalize the ordinary nonempty-crossing phase at the least full flag of the
orbit of the reduced network $K(N)$ and transport the phase of the
corresponding material arm back to $N$. With the usual exceptional and
empty-crossing rules this is a physical phase for the bijection. On adjacency
lists with unit-cost vertex names and label comparisons, one evaluation takes
$O(n+r+6^r\operatorname{poly}(r+1))$ time.
\end{proposition}

\begin{proof}
The ordinary trees on the wires do not change when the selected crossing is
turned. Accessibility from a material upper arm is uniform along each wire
tree, so reduction preserves the crossing heads and their receiving inputs.
In the forest of tree arcs of the target after a cut, no suppressed chain
contains a marked site or a component root. A port-free tree contributes its
minimum and an empty list of marked sites. In a segment with side subtrees
only the continuation can contain marks, and the minimum seen from above is
the lesser of the continuation minimum and the least side label. Thus,
bottom up, reduction preserves the component minima, and the ordered list of
marks within each component. Indeed, a surviving bifurcation visits its two
children in order of their minima, while any side branches removed from a
segment have empty mark lists. Distinct nonroot components have disjoint
label sets and compare by their least labels. This proves that the first
marked site and its receiving input are preserved. The witness labels belong
to the same wire trees throughout the orbit, so their standardization is also
constant. Reduction therefore commutes with the marked turn and with changing
the material upper arm. Its pullback of a phase reversing both involutions
reverses both on the original flags. This argument requires no comparison
between the least keys before and after reduction.

The same minimum calculation in the uncut forest of tree arcs preserves the
relative ranks of the two physical arms. In an empty cut, the two full
descendant regions are disjoint, and the least leaf of each side also
survives. Hence the empty-crossing rule can be evaluated on the reduction.
All that is required for the large network is a postorder traversal to compute
port presence and minima, followed by construction of the retained trees.
This takes $O(n+r)$ time. Sorting the $O(r+1)$ retained labels and making
their canonical graph key takes polynomial time in $r+1$. The search now
uses at most $2\cdot6^r$ flags with $O(r+1)$ vertices each, with polynomial
work per flag. The bound concerns phase evaluation; the recursive grafting
map still operates on the original pieces.
\end{proof}

The two normalizations both define bijections. They can assign different
words to an interior network. For example, take upper arms ending at the two
parents of the same reticulation, whose child is leaf 1. Let the private
continuations be respectively the cherry on $\{2,3\}$ and leaf 4. The
full-network normalization gives $(2112133,(4))$ and the reduced
normalization gives $(3112231,(2))$. Each version decodes with its own
physical phase. Both retain the same tree and maximal boundary encodings.

Over an entire encoding or decoding, this gives a bound of the form
\[
          n^{O(1)}+6^r(r+1)^{O(1)}.
\]
There are at most $2n-1$ recursive calls. The initial reduction at each
call and all operations on the original pieces outside the phase search
take polynomial time in $n$. Charge the kernel search only at ordinary
marked calls, whose two children together have at most $r-1$ reticulations
when the parent has $r$. The same induction used for $H$ bounds the sum
of $6^{r_v}$ over these calls by $H(r)$, where $r_v$ is the count at
the call. The work per kernel step is polynomial in $r+1$.

\appendix
\section{The sign when the marked correspondence is kept fixed}\label{sec:frozen}

Suppose we require the image of each network to be the underlying auxiliary
of one of its two original images under $\Phi$ in Section~\ref{sec:bridge}.
Fix the ordered label set $X$, $n=|X|$, and an interior count
$1\le r\le n-2$. Also fix all label- and reticulation-preserving bijections
used on proper nonempty subsets of $X$. Call this choice $\mathcal E$ and
write $\Phi_{\mathcal E}$ for the resulting flagged bijection, before any
crossing bit is changed. The signs in this section concern this particular
map. They are unnecessary for the construction in Section~\ref{sec:bridge}.

\paragraph{The domain of the residual sign.}
The physical plant has a unique child, its top bifurcation. A physical root
is ordinary if both top children have indegree one, and exceptional if one
is a reticulation. A doubled auxiliary arm is always counted by incidence.
An auxiliary with exactly one arm decoding through $\Phi_{\mathcal E}^{-1}$
to an exceptional physical flag is called mixed. Equivalently, on exactly
one arm its cut marks the least ordinary leaf of the auxiliary donor $O$ (the image of $T$), since
this is the leaf corresponding to the planted free site of the target network.

An exceptional network has a lower description $D=(B,p,y)$. Delete the
physical top bifurcation and its reticulation child, connect the plant to
the other top child and connect the other parent of the reticulation to
its former child. The result $B$ has $n$ leaves and $r-1$ reticulations.
The latter parent becomes a nonplanted free site $p$ of $B$; $y\in\{0,1\}$
identifies its child that had been below the reticulation, in the order of
Section~\ref{sec:physical-cut}. Conversely, split the stem with a new top
bifurcation, split the indicated arc out of $p$ with a new reticulation,
and join the two new vertices. Denote the resulting network by $Q(D)$.
Thus its two exceptional flags are $(Q(D),\epsilon)$, $\epsilon=0,1$.

Let $\mathcal D_{\mathcal E}$ consist of the $D$ for which these flags map
to mixed auxiliaries. Testing one flag suffices. The two cuts of $Q(D)$
are identical except for the stored bit at the planted site. After applying
$\Phi_{\mathcal E}$ this reverses the two port numbers of one reticulation,
transporting the distinguished arc incidence with it. For the other arm,
whether the least ordinary leaf of its donor is marked depends on the underlying
incidences and labels and is unchanged. Components with only ordinary
physical roots, and those in which both auxiliary arms are exceptional,
contribute no data to $\mathcal D_{\mathcal E}$. The tree and maximal
boundaries use their prescribed bijections. Writing $T_{n,j}$ for the
number of networks, the size $m$ of this domain satisfies
\[
        m\le 2(n-r)T_{n,r-1},
\]
since $B$ has $n-r$ free sites other than its plant.

\paragraph{Two pairings.}
Form the bipartite multigraph of $\Phi_{\mathcal E}$. Its vertices are the
underlying physical networks and auxiliaries; its edges are the flagged
correspondences. Each vertex has degree two. One pairing on the lower
flags is $(D,\epsilon)\leftrightarrow(D,1-\epsilon)$. Define a second,
$\theta_{\mathcal E}$, by starting with the edge of $(Q(D),\epsilon)$ and
continuing through each auxiliary and each ordinary physical network by its
other incidence. Stop at the next exceptional physical network and record
its incoming flag $(Q(E),\eta)$. We call the portion thus traversed a
\emph{corridor}. Each operation is a call to $\Phi_{\mathcal E}$ or its
inverse and a change of flag. Its computation uses no sign of the current
size. An equivalent implementation contracts successive ordinary steps.
Every component of the bipartite multigraph is a finite cycle, including
two parallel edges. A corridor starting at a mixed end therefore reaches
an exceptional vertex, possibly its initial vertex through the other flag.
The last auxiliary is mixed since the preceding physical vertex is ordinary.
Reversal proves that $\theta_{\mathcal E}$ is a fixed-point-free pairing
on $\mathcal D_{\mathcal E}\times\{0,1\}$.

Choose a direction around each such bipartite cycle and match a physical
vertex to the auxiliary on its outgoing edge. Write $t(D)$ for the flag
bit selected at $Q(D)$. Exactly one end of a corridor is selected. Hence,
if $\theta_{\mathcal E}(D,\epsilon)=(E,\eta)$, then
\begin{equation}\label{eq:frozen-cocycle}
          t(D)\oplus t(E)=1\oplus\epsilon\oplus\eta.
\end{equation}
Conversely, these equations orient all the corridors consistently, since
the two bits of a given $D$ select opposite incidences. They extend along
the corridors to a perfect matching of each mixed bipartite component.

\paragraph{A cofactor formula.}
Order the elements of $\mathcal D_{\mathcal E}$ by the intrinsic network
key of $B$, then by the free-site rank of $p$ and by $y$. For each pair
of $\theta_{\mathcal E}$ put one edge between its lower data and give it
sign $s=(-1)^{1+\epsilon+\eta}$. This produces a signed degree-two
multigraph. In each component, traverse the cycle of the two pairings
alternately, using each corridor edge once. If there are $k$ such edges,
their sign product is $(-1)^{k+k}=1$, since each of its $k$ lower vertices
supplies the two bits 0 and 1. This covers a loop and a pair of parallel
edges as well. In particular the weights computed from the corridors form
an exact binary cocycle in every fixed choice $\mathcal E$. Its potentials
differ by one additive constant on each component.

Let $A$ be the signed adjacency matrix, adding parallel contributions and
counting a loop twice on the diagonal, and set $M=3I-A$. For the $i$th data
vertex, set $j(i)$ equal to the first nonzero entry index in row $i$ of
$\operatorname{adj}(M)$. A normalized solution is
\begin{equation}\label{eq:frozen-cofactor}
 t_{\mathcal E}(D_i)
     =\big[\operatorname{adj}(M)_{i,j(i)}<0\big].
\end{equation}
Indeed, balance provides signs $u_i\in\{1,-1\}$ with
$s_{ij}=u_i u_j$ on every edge, by multiplying edge signs from one chosen
point in each component. This proves the formula without using these $u_i$
in its computation. For $U=\operatorname{diag}(u_i)$, $UAU=A_0$ is the
unsigned adjacency matrix. It has row sum two, so $M$ is positive definite
and
\[
 UM^{-1}U=(3I-A_0)^{-1}=\sum_{a\ge0}3^{-a-1}A_0^a .
\]
The sum has a positive $ij$ entry exactly when $i,j$ are connected.
Since $\det M>0$, $j(i)$ is the least vertex in its component and the
sign of the indicated cofactor is $u_i u_{j(i)}$. This proves
\eqref{eq:frozen-cocycle} and normalizes the least vertex to zero.
Equivalently, for $m>0$ take $q=3^m+1$ and $w_j=q^{m-j}$,
with indices starting at one. Then $t_{\mathcal E}(D_i)=[(M^{-1}w)_i<0]$,
or the sign can be read from one determinant by replacing column $i$ of
$M$ by $w$. To see this, every nonzero entry of $(3I-A_0)^{-1}$ is at
least $3^{-m}$, using a path of length at most $m-1$ in the series above,
and its row sums are one. The term from the first reachable index therefore
outweighs the sum of all later terms in absolute value.
For $m=0$ the domain is empty. The block of $M$ indexed by the component
of $D$ already determines $t_{\mathcal E}(D)$.

\begin{proposition}[Computing one sign by a cycle walk]\label{prop:cycle-sign}
Start at $(D_0,\epsilon_0)=(D,0)$. At step $i$ compute
$\theta_{\mathcal E}(D_i,\epsilon_i)=(D_{i+1},\eta_i)$ and set
$\epsilon_{i+1}=1\oplus\eta_i$. Stop on returning to $(D,0)$. If $D_j$
is the least lower datum met in this walk, then the cofactor normalization
of~\eqref{eq:frozen-cofactor} gives
\[
                      t_{\mathcal E}(D)=\epsilon_j .
\]
The walk uses one corridor evaluation per lower datum in the component.
\end{proposition}
\begin{proof}
At each visit the walk enters by one incidence and leaves by the other.
As the component is a finite connected graph of degree two, the walk
visits every vertex once before closing, also for a loop or two parallel
edges. By~\eqref{eq:frozen-cocycle},
\[
 t_{\mathcal E}(D_i)\oplus t_{\mathcal E}(D_{i+1})
   =1\oplus\epsilon_i\oplus\eta_i
   =\epsilon_i\oplus\epsilon_{i+1}.
\]
Thus $t_{\mathcal E}(D_i)\oplus\epsilon_i$ is constant along the walk.
At its start this constant is $t_{\mathcal E}(D)$, and at its least
datum it is $\epsilon_j$, because that datum has sign zero.
\end{proof}

Keeping the current flag and the least datum seen with its outgoing bit
suffices, in addition to the data used to evaluate a corridor. No other
component has to be enumerated. The number of corridor evaluations and
the work inside each corridor are separate costs.

\paragraph{Two lower choices with incompatible relative signs.}
Even the relative sign of two fixed data can depend on $\mathcal E$.
Figure~\ref{fig:frozen} depicts the two marked networks and the two corridor constraints.
\ifdefined\TCFigure\else
  \documentclass[border=2pt]{standalone}
  \usepackage{ponsbatle-tikz}
  \TCStandalonetrue
  \begin{document}
\fi

\TCFigure{htbp}{.99}{%
\begin{tikzpicture}[tc diagram,x=1bp,y=-1bp,
  corridor box/.style={tc text,draw=tcInk,fill=white,rounded corners=2.7pt,
    line width=.8pt,minimum width=54bp,minimum height=21bp,inner sep=2pt},
  corridor word/.style={corridor box,draw=tcBlue,text=tcBlue,fill=tcPaleBlue,
    minimum width=86bp}]
  \path[use as bounding box] (0,0) rectangle (455,325);
  \node[tc title,anchor=west] at (11,12)  {Lower network $D$};
  \node[tc title,anchor=west] at (246,12) {Lower network $E$};

  \coordinate (Dplant) at (114,28);   \coordinate (Droot) at (114,45);
  \coordinate (Da)     at (126,63);   \coordinate (Db)    at (144,81);
  \coordinate (Dh)     at (107,101);  \coordinate (Dp)    at (164,100);
  \coordinate (D1)     at (45,125);   \coordinate (D2)    at (107,125);
  \coordinate (D3)     at (147,125);  \coordinate (D4)    at (184,125);
  \draw[tc edge] (Dplant) -- (Droot) -- (D1)
    (Droot) -- (Da) -- (Db) -- (Dp) -- (D4)
    (Da) -- (Dh) (Db) -- (Dh) -- (D2);
  \draw[tc edge,draw=tcTeal,line width=2pt,tc mark] (Dp) -- (D3);

  \coordinate (Eplant) at (342,28);   \coordinate (Eroot) at (342,45);
  \coordinate (Ea)     at (310,70);   \coordinate (Eb)    at (378,70);
  \coordinate (Eh)     at (347,99);   \coordinate (Ep)    at (292,94);
  \coordinate (E1)     at (347,125);  \coordinate (E2)    at (271,125);
  \coordinate (E3)     at (402,125);  \coordinate (E4)    at (312,125);
  \draw[tc edge] (Eplant) -- (Eroot) -- (Ea) -- (Ep) -- (E2)
    (Eroot) -- (Eb) -- (E3) (Ea) -- (Eh) (Eb) -- (Eh) -- (E1);
  \draw[tc edge,draw=tcTeal,line width=2pt,tc mark] (Ep) -- (E4);

  \foreach \network in {D,E}{
    \node[tc plant] at (\network plant) {};
    \foreach \fork in {root,a,b} \node[tc fork] at (\network\fork) {};
    \node[tc retic] at (\network h) {};
    \node[tc ring,draw=tcTeal,fill=white,minimum size=8.5bp] at (\network p) {};
  }
  \foreach \network/\taxon/\ink in {
    D/1/tcInk,D/2/tcInk,D/3/tcTeal,D/4/tcInk,
    E/1/tcInk,E/2/tcInk,E/3/tcInk,E/4/tcTeal}{
    \node[tc leaf,fill=\ink,draw=\ink] at (\network\taxon) {};
    \node[tc hanging taxon,text=\ink] at (\network\taxon) {\taxon};
  }
  \node[tc text,anchor=south west,text=tcTeal] at (169,97) {$p$};
  \node[tc text,anchor=south east,text=tcTeal] at (287,91) {$p$};
  \node[tc text,text=tcTeal] at (114,151) {$y=0$ selects leaf 3};
  \node[tc text,text=tcTeal] at (342,151) {$y=1$ selects leaf 4};

  \draw[tcRule,line width=.7pt] (11,159) -- (444,159) (11,253) -- (444,253);
  \node[tc note,align=center] at (41,180)  {Exceptional flag\\$(D,\epsilon)$};
  \node[tc note,align=center] at (228,180) {Ordinary network\\flags $0\to1$};
  \node[tc note,align=center] at (414,180) {Exceptional flag\\$(E,\eta)$};

  \foreach \choice/\rowY/\startBit/\firstWord/\lastWord/\lastAnn/\relativeSign in {
    0/231/1/31122312/23112132/42/1,
    1/288/0/21132312/23112132/43/0}{
    \begin{scope}[yshift=-\rowY bp]
      \node[tc title,anchor=west] at (11,-24) {Lower choice $\mathcal E_{\choice}$};
      \node[tc text,anchor=east,text=tcOrange] at (444,-24)
        {$t(D)\oplus t(E)=\relativeSign$};
      \node[corridor box]  (start)  at (41,0)  {$(D,\startBit)$};
      \node[corridor word] (wordIn) at (131,0) {$\firstWord\mid 32$};
      \node[corridor box,minimum width=40bp] (ordinary) at (228,0) {$N_{\choice}$};
      \node[corridor word] (wordOut) at (324,0) {$\lastWord\mid\lastAnn$};
      \node[corridor box]  (finish) at (414,0) {$(E,1)$};
      \foreach \from/\toNode in {start/wordIn,wordIn/ordinary,ordinary/wordOut,wordOut/finish}
        \draw[tc arrow,shorten <=2pt,shorten >=2pt] (\from.east) -- (\toNode.west);
    \end{scope}
  }
\end{tikzpicture}%
}{%
\caption{The same lower data $D$ and $E$ in two choices of the smaller
bijections. In each network the green ring marks the free bifurcation $p$
of rank two, and its highlighted outgoing arc identifies the child selected
by $y$. Each corridor runs from an exceptional flag of $Q(D)$ to one of
$Q(E)$ through two augmented words and one ordinary network $N_i$, entered
on flag~0 and left on flag~1. In $N_i=(((a,k),h),((4,h),k))$ the
reticulation $h$ has child~1. For $N_0$, $a=3$ and $k$ has child~2;
for $N_1$, $a=2$ and $k$ has child~3. The endpoint bits give
$1\oplus\epsilon\oplus\eta=1$ for $\mathcal E_0$ and $0$ for
$\mathcal E_1$.}
\label{fig:frozen}
}
\TCFinishFigure

Here is a certificate with $X=[4]$, $r=2$. In the table, a repeated $h$
stands for the same reticulation, and $z$ is its child. A pair denotes a
bifurcation and the plant above the displayed expression is implicit.
We write $w\mid\alpha$ for an augmented word. On three ordered labels,
consider the following two choices of the smaller matching; on another
three-element subset use its increasing relabelling.
\[
\begin{array}{c c c c}
\text{network}&z&\mathcal E_0&\mathcal E_1\\ \hline
 ((1,h),(2,h))&3&12121\mid3&11212\mid3\\
 ((1,h),(3,h))&2&12112\mid3&12121\mid2\\
 ((2,h),(3,h))&1&21121\mid2&21121\mid3\\
 (((2,h),1),h)&3&21121\mid3&12121\mid3\\
 (((3,h),1),h)&2&12121\mid2&21121\mid2\\
 (((1,h),2),h)&3&11212\mid3&12112\mid3
\end{array}
\]
The entries of each row are its two underlying $\Phi$ images, and each
column uses the same six words once. The six rows form one component:
switching columns reverses its perfect matching. Keep the two choices
identical elsewhere, including the tree and maximal boundaries. One further
nonboundary value used in the certificate is common to both choices:
the network $(((3,h),h),1)$ with child $2$ of $h$ has image $11221\mid2$.
It is a separate component and its matching can be chosen to contain this
edge. All other components can be matched identically in the two choices.

Let $D$ have $B=(1,(((3,4),h),h))$, with child $2$ of $h$ and with $p$
marking the cherry $(3,4)$ and $y$ selecting $3$. Let $E$ have
$B=(((2,4),h),(3,h))$, with child $1$ of $h$, $p$ marking $(2,4)$, and
$y$ selecting $4$. Both marked bifurcations have free-site rank two. The
two corridors each contain one ordinary physical network. Its two flag
bits are 0 and 1 in the order of traversal. Each row lists the exceptional
endpoint colours and the successive augmented words.
\[
\begin{array}{c c c c c}
 & (D,\epsilon)&\text{first word}&\text{second word}&(E,\eta)\\ \hline
 \mathcal E_0 &(D,1)&31122312\mid32&23112132\mid42&(E,1)\\
 \mathcal E_1 &(D,0)&21132312\mid32&23112132\mid43&(E,1)
\end{array}
\]
For a direct check, write that ordinary physical as
$(((a,k),h),((4,h),k))$ with two repeated reticulations $h,k$.
In the first row $a=3$, $h$ has child 1 and $k$ has child 2. In the second
$a=2$, $h$ has child 1 and $k$ has child 3. The four physical cut-and-graft
checks in each row use only boundary maps and the smaller values just given.
Equation~\eqref{eq:frozen-cocycle} now forces $t(D)\oplus t(E)=1$ in the
first choice and $t(D)\oplus t(E)=0$ in the second. Thus even allowing an
independent normalization on every component cannot produce a single
function of $(B,p,y)$ valid in all lower choices. For each fixed $\mathcal E$, formula~\eqref{eq:frozen-cofactor}
still determines the normalized sign.

\paragraph{Exchanging two subtrees with the smaller maps fixed.}
We now use the prescribed tree encoding on smaller trees. Already for
$r=1$, moving labelled subtrees within a single component can reverse
the sign.

\begin{proposition}[A two-corridor exchange]\label{prop:subtree-exchange}
Let $A,B$ be nonempty binary trees on disjoint label sets, all of whose
labels exceed $4$. In the lower tree
\[
                  L(A,B)=((1,2),(((3,4),A),B))
\]
mark the top fork $p$ of the right-hand branch and select its child
containing the cherry $(3,4)$. Write $D(A,B)$ for this datum
(Figure~\ref{fig:subtree-exchange}). Then $D(A,B)$ and $D(B,A)$ lie in the same
mixed component, and every orientation of that component satisfies
\[
                  t(D(A,B))\oplus t(D(B,A))=1.
\]
\end{proposition}

\ifdefined\TCFigure\else
  \documentclass[border=2pt]{standalone}
  \usepackage{ponsbatle-tikz}
  \TCStandalonetrue
  \begin{document}
\fi

\TCFigure{htbp}{.78}{%
\begin{tikzpicture}[tc diagram,x=1bp,y=-1bp]
  \path[use as bounding box] (0,0) rectangle (439,142);
  \foreach \offset/\innerTree/\outerTree in {0/A/B,265/B/A}{
    \begin{scope}[xshift=\offset bp]
      \coordinate (top)      at (86,12);
      \coordinate (cherry12) at (36,38);
      \coordinate (p)        at (121,38);
      \coordinate (selected) at (101,66);
      \coordinate (cherry34) at (84,94);
      \coordinate (inner)    at (125,96);
      \coordinate (outer)    at (150,70);
      \coordinate (leaf1)    at (19,66);
      \coordinate (leaf2)    at (53,66);
      \coordinate (leaf3)    at (71,123);
      \coordinate (leaf4)    at (96,123);

      \draw[tc edge] (top) -- (cherry12) (top) -- (p)
        (cherry12) -- (leaf1) (cherry12) -- (leaf2)
        (p) -- (outer) (selected) -- (inner)
        (selected) -- (cherry34) (cherry34) -- (leaf3) (cherry34) -- (leaf4);
      \draw[tc edge,draw=tcTeal,line width=1.6pt] (p) -- (selected);

      \foreach \fork in {top,cherry12,selected,cherry34}
        \node[tc fork] at (\fork) {};
      \node[tc fork,fill=tcTeal,draw=tcTeal] at (p) {};
      \node[tc text,anchor=south west,inner sep=3.5pt] at (p) {$p$};
      \foreach \taxon in {1,2,3,4}{
        \node[tc leaf] at (leaf\taxon) {};
        \node[tc hanging taxon] at (leaf\taxon) {\taxon};
      }

      \foreach \apex/\treeName in {inner/\innerTree,outer/\outerTree}{
        \draw[tc edge,draw=tcTeal,fill=tcPaleGreen]
          (\apex) -- ++(-14,19) -- ++(28,0) -- cycle;
        \path (\apex) ++(0,20) node[tc text,anchor=north,inner sep=1pt] {$\treeName$};
      }
    \end{scope}
  }
\end{tikzpicture}%
}{%
\caption{The lower data $D(A,B)$ and $D(B,A)$. In each tree the
highlighted arc selects the child of $p$ leading to the cherry $(3,4)$.
The triangles stand for entire labelled subtrees. Interchanging $A$ and $B$
reverses the sign. The plant above each tree is omitted.}
\label{fig:subtree-exchange}
}
\TCFinishFigure

\begin{proof}
Start at $(Q(D(A,B)),0)$. Its cut has source $F=((1,2),B)$, target
$T=((3,4),A)$ and a single crossing, at tree arc~$2$ of $F$ and site~$0$
of $T$. On trees the auxiliary keeps the labelled tree itself. In the
auxiliary order, arc~$2$ of $F$ enters leaf~$1$, and the selected leaf
of $T$ is~$3$. Cutting the opposite auxiliary arm exchanges these leaves.
Its receiver is $((1,4),A)$ and its donor is $((2,3),B)$, with crossing
bit~$1$. In the receiver the auxiliary arc entering~$1$ again has rank~$2$.
The physical arc of this rank leads to $A$. In the donor, leaf~$3$ has
rank~$1$, so its physical site is the top fork, where bit~$1$ selects $B$.

Change the flag on this ordinary physical network. Its new source is
$(2,3)$, with the crossing on the stem. Its target is $((1,4),(A,B))$,
with the fork $(A,B)$ marked at site~$3$ and its child $B$ selected.
Starting from $(Q(D(B,A)),0)$ gives exactly this cut with $A$ selected
instead. Grafting on the auxiliary side inserts the same donor leaf on the
receiver stem in both cases. Viewed from the opposite arm, the donor is
therefore that single leaf. Its site is the physical plant, and its bit
records the exceptional flag. The two grafts differ only by exchanging
the ports at that leaf, so the two corridors reach the same exceptional
datum $E$ at flags $\eta$ and $1-\eta$. Applying
\eqref{eq:frozen-cocycle} to the two corridors proves the claim.
\end{proof}

For any $h\geq0$, take $A$ and $B$ to be perfect binary trees of height
$h$, with the same ordered shape and with disjoint consecutive intervals of
labels increasing from left to right. Swapping them changes only terminal
labels. Each such leaf is at distance at least $h+1$ from $p$ and from the
root, with distances measured in the underlying undirected tree. The union
of the two radius-$h$ neighbourhoods, with arc directions, child orders
and visible leaf labels, is therefore identical in the two inputs.
Proposition~\ref{prop:subtree-exchange} rules out a fixed-radius rule even
when both neighbourhoods are available.

\begin{remark}[A direct sign in every interior stratum]\label{rem:direct-sign}
Fix the full-network normalization of Section~\ref{sec:bridge}. Let both
children of the top fork be parents of one reticulation. Attach $1,2,C$
in any order on the two private branches and below the reticulation.
Let $C$ be tree-child on $\{3,\ldots,n\}$ with a tree-arc path from its
plant to leaf~$3$. The three resulting exceptional data $D=(B,p,y)$ satisfy
\[
 t(D)=[y\text{ selects leaf }3]\,[1\text{ is a child of the top fork of }B].
\]

Index $D_U$ by its private source $U$. The crossing lies on its stem, so
the opposite donor is a singleton. Changing its flag exchanges the other
blocks. Changing the ordinary flag exchanges the private blocks. This gives
a triangle. At edge $D_U D_V$ the exceptional bits are $[d_H<d_V]$ and
$[d_H<d_U]$, where $H$ is the third block and $d_W$ is the least leaf
reachable from the plant of $W$ by tree arcs. The minima $1,2,3$ give
$t(D_1)=t(D_C)=1-t(D_2)$ by~\eqref{eq:frozen-cocycle}.

The lower encoder preserves disjoint joins and increasing relabellings.
A tree-reachable minimum stays ordinary (its donor rank in an ordinary cut is zero).
Thus $D_C$ selects~$2$ in
$(1,(2,C))$. Both $D_1$ and $D_2$ select~$3$, and only $D_2$ of these retains top
leaf~$1$. The physical key places $D_C$ first. For $|C|>1$ the first
branch in $D_1$ is internal, and at the next fork in $D_2$ the branch
towards~$2$ is internal (a singleton receives the rank-three graft), or
the other child is reticulate. For $C=3$ the child bit breaks the tie.
Hence the normalized signs are $(0,1,0)$. The block $C$ may have any
$r-1$ reticulations with $1\le r\le n-2$.
\end{remark}

For these prescribed maps, can one read the normalized sign of every mixed datum
from global information on its single marked network without following the corridor orbit?

\FloatBarrier
\end{document}